\documentclass[11pt,reqno]{amsart}
\usepackage[T1]{fontenc}
\usepackage{lmodern,amssymb,mathtools,microtype}
\usepackage[a4paper,left=25mm,right=25mm,top=25mm,bottom=25mm,headheight=14pt]{geometry}
\usepackage{enumitem}
\setlist{topsep=4pt,itemsep=2pt,parsep=0pt}
\newcommand{\proofstep}[1]{\par\smallskip\noindent\textit{#1.}\enspace}
\usepackage{hyperref}
\hypersetup{
	colorlinks=true,
    linkcolor=blue,     
    citecolor=blue,   
    urlcolor=blue,       
    filecolor=blue, 
	pdftitle={Local nonconvexity of bounded realizations of Teichmuller spaces},
	pdfkeywords={Teichmuller spaces; convex geometry; analytic discs}
	}
\allowdisplaybreaks[2]
\newtheorem{theorem}{Theorem}
\newtheorem{lemma}{Lemma}[section]
\newtheorem{proposition}[lemma]{Proposition}
\theoremstyle{remark}

\numberwithin{equation}{section}
\DeclareMathOperator{\Lip}{Lip}
\DeclareMathOperator{\dist}{dist}

\DeclareMathOperator{\conv}{conv}
\newcommand{\C}{\mathbb C}
\newcommand{\R}{\mathbb R}
\newcommand{\D}{\Delta}
\newcommand{\Hh}{\mathcal H}
\newcommand{\Pois}{\mathcal P}
\newcommand{\pair}[2]{\langle #1,#2\rangle}
\newcommand{\CB}{\overline{B}}
\newcommand{\eps}{\varepsilon}
\title[Local nonconvexity of Teichm\"uller realizations]{Local nonconvexity of bounded realizations of Teichm\"uller spaces}
\makeatletter
\@ifundefined{subjclassname@2020}{%
  \@namedef{subjclassname@2020}{%
    \textup{2020} Mathematics Subject Classification}%
}{}
\makeatother
\subjclass[2020]{32G15, 32T40, 32V25}
\keywords{Teichm\"uller space, local convexity, attached analytic discs, support functions}

\author{Le Kuai, Jinsong Liu, Xingsi Pu, and Lang Wang}

\address{Le Kuai: Qiuzhen College, Tsinghua University, Beijing, 100084, China}
\email{kuail23@mails.tsinghua.edu.cn}

\address{Jinsong Liu: State Key Laboratory of Mathematical Sciences, AMSS, Chinese Academy of Sciences, Beijing, 100190, China; School of Mathematical Sciences, University of Chinese Academy of Sciences, Beijing, 100049, China}
\email{liujsong@math.ac.cn}

\address{Xingsi Pu: Mathematical Science Research Center, Chongqing University of Technology, Chongqing, 400054, China}

\email{puxs@cqut.edu.cn}

\address{Lang Wang: School of Mathematical Sciences, Guizhou Normal University, Guiyang, 550025, China.}
\email{wanglang2020@amss.ac.cn}

\begin{document}
\begin{abstract}
In this paper, we prove that a bounded domain biholomorphic to a Teichm\"uller space of complex dimension at least two has no locally convex boundary point. No regularity assumption on the boundary is needed. Under the assumption of local convexity, we construct a nonconstant holomorphic family of analytic discs in the domain. The central disc extends continuously to the closed unit disc and maps a subset of the unit circle of positive measure into the boundary of the domain, which contradicts a rigidity theorem of Tanigawa.

\end{abstract}
\maketitle

\section{Introduction}

Let \(T_{g,m}\) be the Teichm\"uller space of a connected oriented surface
of genus \(g\) with \(m\) punctures, where $2g-2+m>0$. 
Its complex dimension is \(n=3g-3+m\), and the Bers embedding \cite{Bers} realizes it as a bounded domain in \(\C^n\).
For closed surfaces, Kim \cite{Kim} proved that the image of the Bers embedding is not convex. One may ask whether there exists another bounded realization of \(T_{g,m}\) which is convex.

For \(n\ge 2\), the answer to this question is negative. In fact, Markovi\'c \cite{Markovic} proved that the Carath\'eodory and Kobayashi metrics on the Teichm\"uller space of a closed surface of genus at least two do not coincide. 
Subsquently, Gekhtman and Markovi\'c \cite{GM} extended this result to all finite-type Teichm\"uller spaces of complex dimension at least two. 
These two metrics coincide on any bounded convex domain by Lempert's theorem \cite{Lempert}.
From a different perspective, Kuai, Liu, and Wu \cite{KLW} proved that every bounded convex domain admitting a finite-volume quotient is biholomorphic to a bounded symmetric domain, thereby providing a new proof of the nonexistence of bounded convex realizations. 
Their convex-geometric arguments are also instructive.

Let \(D\) be a bounded domain biholomorphic to \(T_{g,m}\), where \(n=3g-3+m\ge2\). It is natural to ask whether \(D\) can be convex near a boundary point. Gupta and Seshadri \cite{GS} raised this question and proved that \(D\) has no locally strictly convex boundary point for closed surfaces. Liu and Wang \cite{LW} excluded locally log-type convex points. Moreover, Pu and Wang \cite{PW} proved that \(D\) cannot be locally convex at a local holomorphic peak point.

Recall that \(q\in\partial D\) is called a \emph{locally convex boundary point} of \(D\) if there exists an open ball \(U\) centered at \(q\) such that \(D\cap U\) is convex. 
In \cite{LPW} we gave a negative answer to the above question for \(n=2\). For \(n\ge3\), we obtained the same conclusion under the additional assumption that \(\partial D\) is of class \(C^2\) near \(q\).

In this paper, we remove the regularity assumption and obtain the following result.

\begin{theorem}\label{thm:main}
Let \(D\subset\C^n\) be a bounded domain biholomorphic to \(T_{g,m}\), where \(n\ge2\). Then \(D\) has no locally convex boundary point.
\end{theorem}

Denote \(\D_r=\{s\in\C:|s|<r\}\) and \(\D=\D_1\). An affine complex
disc centered at \(q\) has the form \(q+sW\), with \(W\ne0\) and
\(|s|<r\) for some \(r>0\).
Suppose that \(D\cap U\) is convex. 
From Lemma~\ref{lem:peak}, it follows that for any \(q\in\partial D\cap U\) there exists an affine complex disc centered at \(q\) and contained in \(\partial D\cap U\). However, this result gives no information on how the directions of these discs vary with \(q\).

In order to apply Tanigawa's theorem, we need a holomorphic family of analytic discs in \(D\). For this family it suffices to require that the radial limits of the central disc belong to \(\partial D\) on a set of positive measure. 

For this purpose, we prove the following result.

\begin{theorem}\label{thm:geom}
Let $D\subset\C^n$ be a domain, $n\ge2$, and $U$ an open ball such that $\Omega=D\cap U$ is nonempty and convex. Suppose that $M$ is a nonempty relatively open subset of $\partial D\cap U$ and that, for any $q\in M$, there exists a nonconstant affine complex disc in $\partial D\cap U$ centered at $q$. Then there exist $r>0$ and a holomorphic mapping
\[	
F:\D\times\D_r\longrightarrow\Omega
\]
depending nontrivially on the second variable. Moreover, $F(\cdot,0)$ extends continuously to $\overline\D$ and
\[
 \big|\{\theta\in[0,2\pi):F(e^{i\theta},0)\in M\}\big|>0.
\]
\end{theorem}

The paper is organized as follows. 
In Section~\ref{sec:inputs} we provide some preliminary results and reduce Theorem~\ref{thm:main} to Theorem~\ref{thm:geom}. 
We consider the projection onto a convex section and prove a rank estimate by using Stokes' formula in Section~\ref{sec:mixed}. 
In Section~\ref{sec:complete} we obtain the estimates for supporting functionals and for the directions of affine discs. 
In Section~\ref{sec:bishop}, we choose the central disc by solving the Bishop equation. 
Finally, we construct the holomorphic family of analytic discs in Section~\ref{sec:bidisc} and complete the proofs of the two theorems.

\section{Preliminaries}\label{sec:inputs}

\subsection{Notation}
We retain the notation of Theorem~\ref{thm:geom}.
As $U$ is open and $\Omega=D\cap U$, we have $\partial\Omega\cap U=\partial D\cap U$. In particular, at each center $q\in M$ we may work with the supporting functionals of the compact convex set $\overline\Omega$.

For a compact convex set $L$, we define the support function and the face on which a real linear functional $\eta$ attains its maximum by
\[
h_L(\eta)=\max_{p\in L}\eta(p),\qquad
F_L(\eta)=\{p\in L:\eta(p)=h_L(\eta)\}.
\]
For a complex-linear covector $\beta$, we may abbreviate $h_L(\operatorname{Re}\beta)$ and $F_L(\operatorname{Re}\beta)$ to $h_L(\beta)$ and $F_L(\beta)$. Moreover, we identify vectors in $\C^j$ with real linear functionals by means of the pairing
\[
\pair{u}{v}=\operatorname{Re}\sum_{k=1}^j u_k\overline{v_k}.
\]
In particular, for $q\in L$ we have $q\in F_L(v)$ if and only if $\pair{u-q}{v}\le0$ for every $u\in L$. Denote by $\CB(a,r)$ the closed ball with center $a$ and radius $r$. Throughout the paper, we denote $C$ as a positive constant which may vary from line to line.

\subsection{Local peaks and disc rigidity}

For a bounded domain $D$, we denote $A(D)=\mathcal O(D)\cap C(\overline D)$.
A boundary point $p\in\partial D$ is called a \emph{local peak point} if there exist a neighborhood $V$ of $p$ and a function
\[
h\in\mathcal O(D\cap V)\cap C^0(\overline D\cap V)
\]
such that $h(p)=1$ and $|h|<1$ on $(\overline D\cap V)\setminus\{p\}$.
We call $h$ a local holomorphic peak function at $p$. If $h$ can be chosen in $A(D)$ with $|h|<1$ on $\overline D\setminus\{p\}$, then $p$ is called a \emph{peak point} for $A(D)$.

For the following characterization of peak points in bounded convex domains, one can see \cite[Theorem~6]{NP} for more details. The implication \textup{(3)}$\Rightarrow$\textup{(1)} is due to Sibony \cite{Sibony}.

\begin{lemma}\label{lem:peak-criterion}
	Let $D\subset\C^n$ be a bounded convex domain and $p\in\partial D$.
Then the following statements are equivalent:
	\begin{enumerate}
		\item $p$ is a peak point for
		$A(D)$;
		\item there is no nonconstant holomorphic map $f:\D\to\partial D$ with
		$f(0)=p$;
		\item there are no $v\ne0$ and $\epsilon>0$ for which
		$p+\lambda v\in\partial D$ whenever $|\lambda|<\epsilon$.
	\end{enumerate}
\end{lemma}

As explained in \cite[Remark~2.1]{LPW}, the proof of
\cite[Theorem~1.15]{PW} also applies to finite-type punctured surfaces
and to local peak functions in the sense above. Thus a locally convex
boundary point of a bounded realization of $T_{g,m}$ with $3g-3+m\ge2$
cannot be a local peak point.

\begin{lemma}\label{lem:peak}
	Let $D\subset\C^n$ be a bounded realization of $T_{g,m}$ with
	$n=3g-3+m\ge2$. If $U$ is an open Euclidean ball and $D\cap U$ is
	convex, then every $q\in\partial D\cap U$ is the center of a nonconstant
	affine complex disc contained in $\partial D\cap U$.
\end{lemma}

\begin{proof}
For any $q\in\partial D\cap U$, take a ball $V$ centered at $q$ with $\overline V\subset U$. Then $D\cap V=(D\cap U)\cap V$ is convex. If $q$ were a peak point for $A(D\cap U)$, the restriction of a peak function to $D\cap V$ would give a local peak function at $q$ for $D$, which is impossible.

From Lemma~\ref{lem:peak-criterion}, it follows that there exists a nonconstant affine complex disc in $\partial(D\cap U)$ centered at $q$. Decreasing its radius if necessary, we get a disc in $\partial(D\cap U)\cap U=\partial D\cap U$.
\end{proof}

We recall a rigidity theorem of Tanigawa \cite[Theorem~1]{Tanigawa} in the form given in \cite[Theorem~2.2]{Antonakoudis}. Suppose that $(\zeta,s)\mapsto f_s(\zeta)$ is a holomorphic mapping from $\D^2$ to $T_{g,m}$. Then $f_s=f_0$ for any $s\in\D$ if
\[
\sup_{0<\rho<1} d_T\bigl(f_0(0),f_0(\rho e^{i\theta})\bigr)=\infty
\]
for a set of $\theta$ of positive angular measure, where $d_T$ is the Teichm\"uller distance.
As in the proof of \cite[Proposition 2.4]{LPW}, we obtain the following result.

\begin{proposition}\label{prop:rigidity}
Let $D$ be a bounded realization of $T_{g,m}$. Let \(r>0\) and $F\colon\D\times\D_r\to D$ be holomorphic. 
Suppose that the radial limit of $F(\cdot,0)$ exists and belongs to $\partial D$ for a set of angles of positive measure. 
Then $F(\zeta,s)=F(\zeta,0)$ throughout $\D\times\D_r$.
\end{proposition}

\begin{proof}
Let $\Phi:D\to T_{g,m}$ be a biholomorphic mapping. For $\zeta,u\in\D$, put $f_u(\zeta)=\Phi(F(\zeta,ru))$.

Fix $\theta$ such that $F(\rho e^{i\theta},0)$ tends to a point of $\partial D$ as $\rho\to1^-$. If $d_T(f_0(0),f_0(\rho e^{i\theta}))$ does not tend to infinity, there exists a sequence $\rho_j\to1^-$ such that $f_0(\rho_j e^{i\theta})$ lies in a fixed closed $d_T$-ball. Since $T_{g,m}$ is locally compact and $d_T$ is complete and geodesic \cite{GL}, this ball is compact by the Hopf--Rinow theorem. Applying $\Phi^{-1}$ to a convergent subsequence, we get a limit point in $D$, a contradiction. Thus
\[
 d_T\bigl(f_0(0),f_0(\rho e^{i\theta})\bigr)\longrightarrow\infty
 \qquad(\rho\to1^-)
\]
for a set of $\theta$ of positive measure. It follows from Tanigawa's theorem that $f_u=f_0$ for any $u\in\D$, which completes the proof.
\end{proof}

Lemma~\ref{lem:peak} and Proposition~\ref{prop:rigidity} reduce Theorem~\ref{thm:main} to Theorem~\ref{thm:geom} with $M=\partial D\cap U$.

\section{A rank estimate}\label{sec:mixed}

For any $q\in M$, decreasing the radius of the affine disc centered at $q$ if necessary, we may assume that it is contained in $M$. We first choose a point $q_0\in M$ and a complex plane $P$ through $q_0$ such that $\overline\Omega\cap P$ contains no nonconstant affine complex disc centered at $q_0$. We shall consider the nearest point projection in $P$.

\subsection{Choice of two sections}

For any $q\in M$, put
\[
 T(q)=\{u:q+tu\in\overline{\Omega}
             \text{ for all sufficiently small real }t\},
 \qquad K(q)=T(q)\cap iT(q).
\]
Here $T(q)$ consists of the directions of the line segments in $\overline\Omega$ with midpoint $q$. To see that $T(q)$ is a real vector space, take $u_1,\ldots,u_d\in T(q)$ which form a basis of its real span. For some $a>0$ we have
\[
 q+\sum_{j=1}^d t_j u_j\in\overline\Omega
 \qquad\text{if } \sum_{j=1}^d |t_j|\le a,
\]
since the points $q\pm au_j$ belong to $\overline\Omega$ and $\Omega$ is convex. Thus every linear combination of the $u_j$ belongs to $T(q)$. In particular, $\overline\Omega$ contains a ball about $q$ in $q+T(q)$. Every supporting functional at $q$ is constant on this ball. Hence the ball lies in $\partial\Omega$.

\begin{lemma}\label{lem:sections}
There exist a point $q_0\in M$ and a neighborhood $M'$ of $q_0$ in $M$ satisfying the following conditions.
\begin{enumerate}[label=\textup{(\roman*)}]
\item Let $k=\dim_\C K(q_0)$ and $d_r=\dim_\R T(q_0)$. Then $k\ge1$ and there exists a constant $\sigma>0$ such that, for any $q\in M'$, $M$ contains a complex $k$-dimensional ball and a real $d_r$-dimensional ball, both closed, with center $q$ and radius $\sigma$.
\item Translate $q_0$ to the origin and set $K_0=K(q_0)$. For any $a_*\in\Omega$ there are a complex subspace $P$ and a real subspace $Y$ with $a_*\in Y\subset P$ and
\begin{equation}\label{eq:split}
 \C^n=K_0\oplus_\C P,\qquad \C^n_\R=T(q_0)\oplus_\R Y.
\end{equation}
Writing $\Omega_P=\Omega\cap P$ and $\Omega_Y=\Omega\cap Y$, we have
\[
 \overline{\Omega}_P=\overline{\Omega}\cap P,\qquad
 \overline{\Omega}_Y=\overline{\Omega}\cap Y.
\]
In $\overline{\Omega}_Y$, $q_0$ is extreme. There is no nonconstant affine complex disc in
$\overline{\Omega}_P$ centered at $q_0$.
\end{enumerate}
\end{lemma}
\begin{proof}
\textup{(i)}
For positive integers $k,d,j$, denote by $E_{k,d,j}$ the set of points $q\in M$ at which $\overline\Omega$ contains a closed complex $k$-ball and a closed real $d$-ball of radius $1/j$ both centered at $q$. Let $q_\nu\in E_{k,d,j}$ and $q_\nu\to q\in M$. By compactness of the Grassmannians, we can take a subsequence along which both planes converge. Since the two limiting balls with center $q$ are still contained in $\overline\Omega$, we have $E_{k,d,j}$ is relatively closed in $M$.

By the assumption on $M$, we have $M=\bigcup_{j\ge1}E_{1,2,j}$. Since $M$ is locally compact, Baire's theorem implies that some $E_{1,2,j}$ has nonempty interior in $M$. Among all $E_{k,d,j}$ with this property, we choose $E_{k,d_r,j}$ such that $k+d_r$ is maximal, and let $M'$ be its relative interior.

It remains to find $q_0\in M'$ at which both dimensions are attained. Considering the ball in $q+T(q)$ and its intersection with $q+K(q)$, we see that the points of $M'$ at which $\dim_\C K(q)>k$ or $\dim_\R T(q)>d_r$ belong to
\[
 \bigcup_{l\ge j}\bigl(E_{k+1,d_r,l}\cup E_{k,d_r+1,l}\bigr).
\]
By the choice of $k,d_r$, each of these closed sets has empty interior in $M$. Applying Baire's theorem again, we can choose $q_0\in M'$ outside this union. 
Then $\dim_\C K(q_0)=k$ and $\dim_\R T(q_0)=d_r$. 
By using the balls lie in $\partial\Omega$ and taking $M'$ smaller and decreasing their common radius, we can assume that they lie in $M$.

\textup{(ii)} We may assume that $q_0=0$. As $a_*\in\Omega$ and any supporting hyperplane at $q_0$ contains $T(q_0)$, we obtain $a_*\notin T(q_0)$. 
By taking a complex complement $P$ of $K_0$ containing $a_*$, and then a real complement $Y$ of $T(q_0)\cap P$ in $P$ containing $a_*$. Note that
\[
 T(q_0)=K_0\oplus_\R\bigl(T(q_0)\cap P\bigr).
\]
This proves \eqref{eq:split}.

For $S=P$ or $Y$ and $p\in\overline\Omega\cap S$, it follows from convexity that $(1-t)p+ta_*\in\Omega\cap S$ for any $0<t\le1$. 
Letting $t\to0$, we get $\overline\Omega\cap S=\overline{\Omega\cap S}$. Finally, a line segment in $\overline{\Omega}_Y$ with midpoint $q_0$ has direction in $T(q_0)\cap Y=\{0\}$. Similarly, the direction of an affine complex disc in $\overline{\Omega}_P$ centered at $q_0$ belongs to $K_0\cap P=\{0\}$.
\end{proof}

Now we fix $P$ and $Y$ as above and put $n_0=\dim_\C P=n-k$ and $N=2n_0$. Since $a_*\in P$ and $a_*\ne0$, we have $n_0\ge1$. We prove the following two properties of the sections near $q_0$.

\begin{lemma}\label{lem:reflection}
There are relatively open neighborhoods $M_0\subset\subset M_1\subset\subset M$ of $q_0$ such that the following properties hold.
\begin{enumerate}[label=\textup{(\roman*)}]
\item For any $q\in M_1,$ there is a real $d_r$-plane $T_q$ with $q+\CB_{T_q}(0,\sigma)\subset\overline\Omega$ for a fixed $\sigma>0$ such that the projection of $T_q$ onto $\C^n_\R/Y$ is invertible with uniformly bounded inverse. For any $q\in M_0$, there is $u_q\in T_q$ such that $|u_q|\le C_1|q-q_0|$ and
\begin{equation}\label{eq:reflected-contact}
 p_q=q+u_q\in\overline{\Omega}_Y\cap M_1,\qquad
 q-u_q\in\overline{\Omega}.
\end{equation}
Moreover, if $q\in M_0\cap P$, then both endpoints lie in $\overline{\Omega}_P$ and every supporting functional of $\overline{\Omega}_P$ at $q$ also attains its maximum at $p_q$.
\item Fix $e_0\in K_0\setminus\{0\}$. For each $q\in M_1$, there exists $W=e_0+w$ with $w\in P$ and $|w|\le C_2$ such that
\begin{equation}\label{eq:plaque}
 q+sW\in\overline{\Omega}\qquad (|s|\le r_0)
\end{equation}
for a common $r_0>0$. Moreover, all these discs lie in $M$.
\end{enumerate}
\end{lemma}
\begin{proof}
For $q$ near $q_0$, let $T_q$ and $K_q$ be the real and the complex linear subspaces parallel to the two balls in Lemma~\ref{lem:sections}\textup{(i)}. 
We claim that
\[
 T_q\longrightarrow T(q_0),\qquad K_q\longrightarrow K_0\qquad(q\to q_0).
\]
In fact, by taking a convergent subsequence of the planes, we obtain balls of the same radius at $q_0$. Therefore,  the limiting subspaces are contained in $T(q_0)$ and $K_0$ respectively. By comparing the dimensions, we can get the assertion.

\textup{(i)} Let $\pi:\C^n_\R\to\C^n_\R/Y$ be the quotient mapping. Since $\pi|_{T(q_0)}$ is invertible by \eqref{eq:split}, for $q$ in a neighborhood $M_1$ of $q_0$ we have $\|(\pi|_{T_q})^{-1}\|\le C_1$. Take $u_q$ such that
\[
 \pi u_q=-\pi(q-q_0),\qquad u_q\in T_q.
\]
Then $p_q=q+u_q\in Y$ and $|u_q|\le C_1|q-q_0|$. For $q$ sufficiently close to $q_0$ we have $|u_q|<\sigma$, so $q+u_q,q-u_q\in\overline\Omega$. Since $q$ is the midpoint of these two points, both belong to every supporting hyperplane at $q$. As $p_q\to q_0$, we obtain \eqref{eq:reflected-contact} by taking $q\in M_0\subset\subset M_1$. If $q\in P$, then $u_q=p_q-q\in P$ and the same argument applies to $\overline{\Omega}_P$.

\textup{(ii)} Let $\pi_0$ be the projection onto $K_0$ along $P$. Similarly, $\pi_0|_{K_q}$ has a uniformly bounded inverse for $q$ close to $q_0$. Take $W=(\pi_0|_{K_q})^{-1}e_0$. Then $W-e_0\in P$ and $|W|\le C|e_0|$. Choosing $r_0>0$ such that $Cr_0|e_0|<\sigma$, we get \eqref{eq:plaque}.
\end{proof}

\subsection{The nearest point projection}
For $X\in P$, let $q(X)$ be the nearest point of $\overline{\Omega}_P$ to $X$. 
If $X\notin\overline{\Omega}_P$, then $X-q(X)$ is an outer normal to $\overline{\Omega}_P$ at $q(X)$. In orthonormal complex coordinates on $P$, we define
\[
 \begin{aligned}
  q(X)&=\operatorname{proj}_{\overline{\Omega}_P}(X),&
  v(X)&=X-q(X),\\
  \beta(X)(u)&=\sum_{j=1}^{n_0}u_j\overline{v_j(X)},&
  \Gamma(X)&=(q(X),\beta(X)).
 \end{aligned}
\]
For any $p\in\overline{\Omega}_P$ we have $|X-q(X)|^2\le |X-q(X)-t(p-q(X))|^2$ for $0\le t\le1$. Dividing the difference by $t$ and letting $t\to0^+$, we obtain
\[
 \pair{p-q(X)}{v(X)}\le0.
\]
Write $\delta q=q(X_1)-q(X_2)$ and $\delta v=v(X_1)-v(X_2)$. Taking $X=X_1$ and $p=q(X_2)$ and then interchanging $X_1$ and $X_2$, we get
\begin{equation}\label{eq:minty}
 \pair{\delta q}{v(X_1)}\ge0,\qquad
 \pair{\delta q}{v(X_2)}\le0,\qquad
 \pair{\delta q}{\delta v}\ge0.
\end{equation}
Since $X_1-X_2=\delta q+\delta v$, Cauchy--Schwarz inequality and \eqref{eq:minty} give
\begin{equation}\label{eq:bilip}
 \frac{|X_1-X_2|}{\sqrt{2}}\le
 |\Gamma(X_1)-\Gamma(X_2)|=
 \bigl(|\delta q|^2+|\delta v|^2\bigr)^{1/2}
 \le |X_1-X_2|.
\end{equation}
It follows from \eqref{eq:bilip} that the real rank of $D\Gamma(X)$ is $N$ almost everywhere. For the construction of analytic discs we need the $N$ vectors $\partial\Gamma/\partial X_j$ to be linearly independent over $\C$ on a set of positive measure. Here $X_1,\ldots,X_N$ denote real coordinates on $P_\R$. For convenience, we write
\[
 \det\nolimits_\C D\Gamma(X)=\det\nolimits_\C\left(\frac{\partial\Gamma}{\partial X_1}(X),\ldots, \frac{\partial\Gamma}{\partial X_N}(X)\right)
\]
in complex coordinates on $P\times P^*$.

\subsection{Proof of the rank estimate}

\begin{lemma}\label{lem:stokes}
Let $f$ be Lipschitz on a cylinder $B_0$ (a closed real ball times a closed interval). For every smooth $(\dim B_0-1)$-form $\omega$ near $f(B_0)$,
\[
 \int_{\partial B_0}(f|_{\partial B_0})^*\omega
 =\int_{B_0} f^*(d\omega).
\]
Here  we use the induced orientation on each face and compute the pullback with the restriction of $f$ to that face.
\end{lemma}
\begin{proof}
For the general theory of Lipschitz chains, one can see \cite{Whitney} for more details. We now give the argument for a cylinder. To do this, we take a Lipschitz extension of $f$ to a neighborhood of $B_0$ and mollify it. Then the resulting smooth maps $f_\nu$ converge uniformly to $f$ and have a common Lipschitz bound. The same is true in local coordinates on each face.

For Lipschitz functions $f_1,\ldots,f_j$, we have the following identity
\[
 df_1\wedge\cdots\wedge df_j=d(f_1\,df_2\wedge\cdots\wedge df_j)
\]
 in the sense of distributions. Indeed, local mollification implies the convergence of the gradients in $L^p_{\rm loc}$ for every $1\le p<\infty$. Thus the products of the derivatives converge in $L^1_{\rm loc}$ by H\"older's inequality.

We now apply this identity to the components of $f_\nu$ and $f$. The first derivatives converge distributionally by uniform convergence. Suppose the minors of order $j-1$ converge distributionally. By the uniform $L^\infty$ bound, the weak-$*$ convergence holds in $L^\infty$. Since $f_{\nu,1}\to f_1$ uniformly, the products of $f_{\nu,1}$ with these minors converge weakly-$*$ to the corresponding products for $f$. By taking the exterior derivative, we know that the distributional convergence of the minors of order $j$ holds.

After considering the same argument in the coordinates of each face, we obtain the weak-$*$ convergence of the tangential minors. Since the coefficients of $\omega$ and $d\omega$ evaluated at $f_\nu$ converge uniformly to those evaluated at $f$, we can pass to the limit in Stokes' formula for $f_\nu$.
\end{proof}

In order to apply the above formula, we shall integrate over a ball centered at $q_0$. We need the rank estimate on the part of this ball where $\beta(X)\ne0$.

\begin{lemma}\label{lem:minty}
Let $R_1>0$ be sufficiently small. Then
\[
 \big|\{X\in B_P(q_0,R_1)\setminus\overline{\Omega}_P:
                 \det_\C D\Gamma(X)\ne0\}\big|>0,
\]
where $|\cdot|$ denotes the $N$-dimensional Lebesgue measure.
\end{lemma}
\begin{proof}
Put $O=B_P(q_0,R_1)$. We first consider the whole ball $O$. To prove that $\det_\C D\Gamma$ is nonzero on a set of positive measure in $O$, it suffices to find a continuous function $f$ on $\Gamma(\overline O)$ such that
\[
 \int_O f(\Gamma(X))\det_\C D\Gamma(X)\,dX\ne0.
\]
For this purpose we make the following change of coordinates.

Let $a=q(X)-q_0$ and $b=\overline{v(X)}$. Regarding $b$ as the coordinate vector of $\beta(X)$, we put
\[
 z(X)=\mathcal L(a,b)=\left(a+b,\frac{a-b}{i}\right),\qquad
 \mathcal Q(z)=\sum_{\nu=1}^{N}z_\nu^2.
\]
Now we orient $P_\R$ by the ordered coordinates $(\operatorname{Re}X,\operatorname{Im}X)$. 
Note that the map $\mathcal L$ is complex linear and invertible.
By using $a+\overline b=X-q_0$ and $\mathcal Q(\mathcal L(a,b))=4\sum_j a_jb_j$, in the real coordinates $(\operatorname{Re}X,\operatorname{Im}X)$, we can get
\[
 \operatorname{Re}z(X)=X-q_0,\qquad
 \tfrac14\operatorname{Re}\mathcal Q(z(X))
 =\operatorname{Re}\sum_j a_jb_j
 =\pair{q(X)-q_0}{v(X)}\ge0,
\]
where the last inequality follows from $q_0\in\overline{\Omega}_P$ and the definition of the nearest point projection.

If $\operatorname{Re}\mathcal Q(z(X))$ were positive on $\partial O$, then the factor $e^{-s^4\mathcal Q}$ would tend to zero uniformly as $s\to\infty$. 
Moreover, we have $b=0$ for $X\in\partial O\cap\overline{\Omega}_P$ and hence get $\mathcal Q(z(X))=0$. 
Therefore, we shall  find a holomorphic polynomial $\Psi$ satisfying
\[
 \Psi(0)=0,\qquad \operatorname{Re}\Psi(z(X))>0\quad(X\in\partial O).
\]

Let $V=T(q_0)\cap P$. Since $V\cap iV=K_0\cap P=\{0\}$, a real basis of $V$ is linearly independent over $\C$.  We complete it to a complex basis of $P$ and denote the dual basis by $\ell_1,\ldots,\ell_{n_0}$. We then consider the polynomials
\[
 H(a)=\sum_{j=1}^{n_0}\ell_j(a)^2,\qquad
 R(a,b)=H(a)+b(q_0+a-a_*),
\]
where $b$ acts on $P$ as a complex linear functional. If $a\in V$, all the $\ell_j(a)$ are real. Thus $H(a)>0$ for $a\in V\setminus\{0\}$.

On the other hand, take $\rho>0$ such that $\CB_P(a_*,\rho)\subset\Omega_P$. Since $\operatorname{Re}b$ attains its maximum on $\overline{\Omega}_P$ at $q(X)$, we obtain
\[
 \operatorname{Re}b(q(X)-a_*)\ge
 \max_{|u|\le\rho}\operatorname{Re}b(u)=\rho|b|.
\]

We claim that the convex hull of
\[
 \mathcal A=\{(a,\operatorname{Re}R(a,b)):X\in\partial O\}
       \subset P_\R\times\R
\]
does not contain the origin. In fact, let $X_j\in\partial O$, $u_j=q(X_j)-q_0$ and $\eta_j=\beta(X_j)$. We only need to consider the case where $\sum_jt_ju_j=0$, $t_j>0$ and $\sum_jt_j=1$. For each $j$ we have
\[
 -t_ju_j=\sum_{k\ne j}t_k u_k+t_j\cdot0\in\overline{\Omega}_P-q_0.
\]
As $u_j\in\overline{\Omega}_P-q_0$, the segment joining $-t_ju_j$ and $u_j$ is contained in $\overline{\Omega}_P-q_0$. In particular, $u_j\in V$. Moreover, $u_j=0$ and $\eta_j=0$ would imply $X_j=q_0$, contrary to $X_j\in\partial O$. 
Therefore, we get
\[
 \sum_j t_j\operatorname{Re}R(u_j,\eta_j)\ge\sum_jt_j\bigl(H(u_j)+\rho|\eta_j|\bigr)>0.
\]
It means that any point of $\conv\mathcal A$ with first coordinate zero has positive last coordinate. 
Moreover, as $\conv\mathcal A$ is compact and by the separation theorem, there exist $\ell\in P^*$ and $\kappa\in\R$ such that
\[
 \operatorname{Re}\ell(a)+\kappa t>0,\qquad (a,t)\in\mathcal A.
\]
Hence, the polynomial $\Psi$ defined by
\[
 \Psi(\mathcal L(a,b))=\ell(a)+\kappa R(a,b)
\]
has the required properties.

Denote $z_\tau=\operatorname{Re}z+i\tau\operatorname{Im}z$ and $\mathcal Z(X,\tau)=z_\tau(X)$ for $0\le\tau\le1$. 
For $s>0$, put
\[
 \omega_s(w)=e^{-s^4\mathcal Q(w)-s\Psi(w)}\,dw_1\wedge\cdots\wedge dw_N,
 \qquad I_\tau(s)=\int_O z_\tau^*\omega_s .
\]
We shall compare $I_1(s)$ with $I_0(s)$. The factor $e^{-s\Psi}$ gives decay on $\partial O$ at $\tau=1$. 
At $\tau=0$ the Gaussian has scale $s^{-2}$, on which $s\Psi$ tends to zero.

\medskip
\proofstep{{\bf Claim 1:} $|I_1(s)-I_0(s)|\le Ce^{-cs}$ for large $s$}

Since $d\omega_s=0$, by using Lemma~\ref{lem:stokes} we have
\[
 I_1(s)-I_0(s)=-\int_{\partial O\times[0,1]}\mathcal Z^*\omega_s,
\]
where the upper face has the orientation of $O$. 
Tnen it remains to estimate the integral on the right. 
For $X\in\partial O$, we have $|\operatorname{Re}z(X)|=R_1$ and hence
\[
 \operatorname{Re}\mathcal Q(z_\tau)
 =(1-\tau^2)R_1^2+\tau^2\operatorname{Re}\mathcal Q(z)
 \ge (1-\tau^2)R_1^2.
\]
By compactness of $\partial O$ and the choice of $\Psi$, we can take $0<\delta<1$ and $c>0$ such that $\operatorname{Re}\Psi(z_\tau(X))\ge c$ for $X\in\partial O$ and $1-\delta\le\tau\le1$. For $0\le\tau\le1-\delta$, we have $1-\tau^2\ge\delta$. Since $\Psi\circ\mathcal Z$ is bounded,
\[
 \operatorname{Re}(s^4\mathcal Q+s\Psi)(z_\tau)
 \ge s^4\delta R_1^2-Cs.
\]
Combining the two estimates, we obtain the following
\[
 \operatorname{Re}(s^4\mathcal Q+s\Psi)(z_\tau)\ge cs
 \quad\text{on }\partial O\times[0,1]
\]
 for all sufficiently large $s$.
 
As the restriction of $\mathcal Z$ to the lateral boundary is Lipschitz, we have the coefficients of the pullback of $dw_1\wedge\cdots\wedge dw_N$ are bounded almost everywhere in local coordinates. This implies the desired inequality $|I_1(s)-I_0(s)|\le Ce^{-cs}$.

\medskip
\proofstep{{\bf Claim 2:} $s^{2N}I_0(s)\to\pi^{N/2}$}

For $\tau=0$ we have $z_0(X)=X-q_0$ and $\mathcal Q(z_0(X))=|X-q_0|^2$. Taking $u=s^2(X-q_0)$, we get
\[
 s^{2N}I_0(s)=
 \int_{|u|<s^2R_1}e^{-|u|^2-s\Psi(u/s^2)}\,du .
\]
Since $\Psi(0)=0$, for $|u|<s^2R_1$ we have
\[
 |s\Psi(u/s^2)|\le \sup_{|w|\le R_1}\|D\Psi(w)\|\,|u|/s.
\]
For each fixed $u\in\R^N$, we then have $|u|<s^2R_1$ for all sufficiently large $s$ and $s\Psi(u/s^2)\to0$. 
After extension by zero, the integrand can be bounded by $e^{-|u|^2+C|u|}\in L^1(\R^N)$ for $s\ge1$. 
By using the dominated convergence theorem, we obtain
\[
 \lim_{s\to\infty}s^{2N}I_0(s)
 =\int_{\R^N}e^{-|u|^2}\,du=\pi^{N/2},
\]
which proves Claim~2.

Appiying Claim~1, we know that replacing $I_0(s)$ by $I_1(s)$ changes the scaled integral by at most $Cs^{2N}e^{-cs}\to0$. 
In particular, we have the following for all sufficiently large $s$
\[
 0\ne I_1(s)=\int_O e^{-s^4\mathcal Q(z(X))-s\Psi(z(X))}
                 \det\nolimits_\C Dz(X)\,dX.
\]
Note that the weight depends on $\Gamma(X)$ continuously, and $\det_\C Dz=(\det_\C\mathcal L)\det_\C D\Gamma$ almost everywhere.
If $\det_\C D\Gamma$ vanished almost everywhere in $O$, then the integral would be zero. 
Thus on a set of positive measure in $O$, we have $\det_\C D\Gamma\ne0$ .

It remains to exclude the points of $\overline{\Omega}_P$. Let $X\in\overline{\Omega}_P$ be a differentiability point of $\Gamma$. For any $y\in\Omega_P$ and $0\le t\le1$, we have $X+t(y-X)\in\overline{\Omega}_P$. Therefore, since $\beta$ vanishes on $\overline{\Omega}_P$, the following holds
\[
 D\beta(X)(y-X)=\lim_{t\downarrow0}
 \frac{\beta(X+t(y-X))-\beta(X)}t=0\qquad(y\in\Omega_P).
\]
 Because $\Omega_P-X$ is a nonempty open subset of $P_\R$, we get $D\beta(X)=0$. Thus all the columns of $D\Gamma(X)$ belong to $P\times\{0\}$, whose complex dimension is $n_0<N$. This completes the proof.
\end{proof}

Note that if $\det_\C D\Gamma(X)\ne0$, then the columns of $D\Gamma(X)$ form a complex basis of $P\times P^*$. By projecting them onto the second factor, we obtain
\[
 \operatorname{span}_\C\operatorname{im}D\beta(X)=P^*.
\]
We shall use this fact in estimating the directions of the affine discs.

\section{Estimates for the supporting functionals and the affine discs}\label{sec:complete}

In this section, we  modify $\Gamma$ in a neighborhood of a point where $\det_\C D\Gamma\ne0$, keeping its values on a set of positive measure. Fix $R_*>0$ such that $\CB(a_*,R_*)\subset\Omega$ and let
\[
 \mathcal W=B_P(q_0,R_1)\setminus\overline{\Omega}_P.
\]
For any $X\in\mathcal W$, $v(X)\ne0$ and $q(X)\in\partial_P\overline{\Omega}_P\subset\partial\Omega$. Since $q(q_0)=q_0$, it follows from \eqref{eq:bilip} that
\[
 |q(X)-q_0|\le |X-q_0|<R_1.
\]
Thus, for $R_1$ sufficiently small, $q(X)\in M_0$ and $|q(X)-q_0|\le R_*/4$. Denote by $p_X=p_{q(X)}$ the point in $M_1\cap Y$ given by Lemma~\ref{lem:reflection}.

Note that, by Lemma~\ref{lem:minty}, we may decrease $R_1$ and still have a set of positive measure in $\mathcal W$ on which $\det_\C D\Gamma\ne0$. We shall choose $X_0$ to be a density point of a compact set of such points. The balls used for averaging will all be contained in a neighborhood of $X_0$ in $\mathcal W$.

\subsection{Extension of supporting functionals}

We first consider the restriction of a supporting functional to $Y$. Denote by $h_0$ the support function of $\overline{\Omega}_Y$ and let
\[
 \mathcal V=\{\eta\in Y^*:F_{\overline{\Omega}_Y}(\eta)\cap M_1\ne\varnothing\}.
\]
Recall that for any $p\in M_1$ and $u\in T_p$ with $|u|=1$, we have $p\pm\sigma u\in\overline\Omega$, where $\sigma$ is independent of $p$ by Lemma~\ref{lem:reflection}.

\begin{lemma}\label{lem:lift}
Each $\eta\in\mathcal V$ admits a unique lift $\widehat\alpha(\eta)\in(\C^n)^*$ satisfying
\[
 \operatorname{Re}\widehat\alpha(\eta)|_Y=\eta,\qquad
 h_{\overline\Omega}(\widehat\alpha(\eta))=h_0(\eta).
\]
The map $\eta\mapsto\widehat\alpha(\eta)$ is Lipschitz on $\mathcal V$. For $\eta\ne0$, the lift supports $\overline\Omega$ at every point of $F_{\overline{\Omega}_Y}(\eta)$.

\end{lemma}
\begin{proof}
Let $p\in F_{\overline{\Omega}_Y}(\eta)\cap M_1$. If such a functional exists, its real part $\rho$ attains its maximum on $\overline\Omega$ at $p$. Considering the two points $p\pm\sigma u$, we have $\rho(u)=0$ for any unit vector $u\in T_p$. Thus $\rho$ is uniquely determined by
\[
 \rho(y+u)=\eta(y),\qquad y\in Y,\quad u\in T_p.
\]

It remains to check that $\rho(z)\le\rho(p)$ for $z\in\overline\Omega$. Write $z-p=y+u$ as above and choose $0<t<1$ so small that $t|u|/(1-t)<\sigma$. By the convexity of $\overline\Omega$ we have
\[
 (1-t)\left(p-\frac{t}{1-t}u\right)+tz=p+ty\in\overline{\Omega}_Y.
\]
Consequently,
\[
 t\bigl(\rho(z)-\rho(p)\bigr)=\eta(p+ty)-\eta(p)\le0.
\]
It follows that $\widehat\alpha(\eta)=\rho-i\rho\circ i$ has the required properties. In particular, $\rho$ takes its maximum at each point of $F_{\overline{\Omega}_Y}(\eta)$.

Now let $\eta_1,\eta_2\in\mathcal V$ and choose $p_1,p_2$ as above. For convenience, write $\rho_i=\operatorname{Re}\widehat\alpha(\eta_i)$, $\Delta\rho=\rho_2-\rho_1$ and $\Delta\eta=\eta_2-\eta_1$. For $u\in T_{p_1}$ with $|u|=1$, let $z_\pm=p_1\pm\sigma u$. Since $\rho_1(z_\pm)=\rho_1(p_1)\ge\rho_1(p_2)$ and $\rho_2(z_\pm)\le\rho_2(p_2)$, we obtain
\begin{equation}\label{eq:lift}
 \Delta\rho(z_\pm-p_2)\le0,\qquad
 \sigma|\Delta\rho(u)|\le\Delta\eta(p_2-p_1)
 \le\operatorname{diam}(\Omega)|\Delta\eta|.
\end{equation}
On the other hand, $\Delta\rho|_Y=\Delta\eta$. By Lemma~\ref{lem:reflection}, the projections associated with $Y\oplus T_{p_1}$ are uniformly bounded. Combining this with \eqref{eq:lift}, we get $\|\Delta\rho\|\le C|\Delta\eta|$, which proves the Lipschitz continuity of $\widehat\alpha$.
\end{proof}

Let $\widehat\beta(\eta)=\widehat\alpha(\eta)|_P$ and $\eta(X)=\operatorname{Re}\beta(X)|_Y$. We show that $\beta(X)$ can be recovered from $\eta(X)$. The estimate \eqref{eq:sep} below will be used to locate the maximum of the functional obtained after averaging.

\begin{lemma}\label{lem:separate}
For all sufficiently small $R_1$ and all $X\in\mathcal W$, we have $\eta(X)\in\mathcal V$ and
\begin{equation}\label{eq:agreement}
 \widehat\beta(\eta(X))=\beta(X),\qquad
 h_{\overline\Omega}(\widehat\alpha(\eta(X)))
   =h_{\overline{\Omega}_P}(\beta(X))=h_0(\eta(X)).
\end{equation}
Both $q(X)$ and $p_X$ are contacts of the lift. Moreover, there exist a ball $V_0$ about $q_0$ with $\overline V_0\cap\partial\Omega\subset M_1$, $a_*\notin V_0$, and $\ell\in Y^*$, $\gamma>0$ such that
\begin{equation}\label{eq:sep}
 \ell(p_X)-\ell(p')\ge\gamma
 \qquad\bigl(X\in\mathcal W,\ p'\in\overline{\Omega}_Y\setminus V_0\bigr).
\end{equation}
\end{lemma}
\begin{proof}
By the definition of $q(X)$ and Lemma~\ref{lem:reflection}, $\operatorname{Re}\beta(X)$ attains its maximum on $\overline{\Omega}_P$ at both $q(X)$ and $p_X$. Since $p_X\in M_1\cap Y$, we have $\eta(X)\in\mathcal V$. Note that $Y\subset P$, so the decomposition $\C^n_\R=Y\oplus T_{p_X}$ gives
\[
 P_\R=Y\oplus(T_{p_X}\cap P).
\]
The real parts of $\beta(X)$ and $\widehat\beta(\eta(X))$ agree on $Y$. Both vanish on $T_{p_X}\cap P$ since they attain their maxima at $p_X$ and $p_X\pm\sigma u\in\overline{\Omega}_P$ for every unit vector $u$ in this subspace. Hence $\widehat\beta(\eta(X))=\beta(X)$. 
By taking real parts at $p_X$, then we obtain \eqref{eq:agreement}, and the maximum of $\operatorname{Re}\widehat\alpha(\eta(X))$ is also attained at $q(X)$.

We now choose a ball $V_0$ about $q_0$ such that $\overline V_0\cap\partial\Omega\subset M_1$ and $a_*\notin V_0$. Since $q_0$ is an extreme point of $\overline{\Omega}_Y$, it does not belong to the compact convex hull of $\overline{\Omega}_Y\setminus V_0$. By separation, there exist $\ell\in Y^*$ and $\gamma>0$ such that
\[
 \ell(q_0)-\ell(p')\ge2\gamma,\qquad p'\in\overline{\Omega}_Y\setminus V_0.
\]
From \eqref{eq:reflected-contact}, then we obtain $|p_X-q_0|\le(1+C_1)|q(X)-q_0|$. By taking $R_1$  small such that $|\ell|(1+C_1)R_1\le\gamma$, we obtain \eqref{eq:sep}.
\end{proof}

\subsection{An estimate for the extension}

By Lemma~\ref{lem:minty}, the set of points $a\in\mathcal W$ with $\det_\C D\Gamma(a)\ne0$ has positive measure. 
To choose $X_0$, we first estimate the remainder in the linear approximation of $\Gamma$. 
Now we fix such $a$, and put
\[
 R_j(a)=\sup_{0<|h|\le 1/j}
 \frac{|\Gamma(a+h)-\Gamma(a)-D\Gamma(a)h|}{|h|}.
\]
Since $\Gamma$ is differentiable at $a$, we obtain $R_j(a)\to0$ as $j\to\infty$. 
By the quotient is continuous in $h\ne0$ for fixed $a$ , the supremum is unchanged if we restrict $h$ to vectors with rational coordinates. 
The measurability of $R_j$ now follows from that of $D\Gamma$.

The set of differentiability points $a\in\mathcal W$ with $\det_\C D\Gamma(a)\ne0$ has positive finite measure. By Egorov's theorem, $R_j\to0$ uniformly on a subset of positive measure.
By inner regularity we may take this subset to be compact.
Denoting it by $F_0$, we have
\[
 \det_\C D\Gamma(a)\ne0\quad(a\in F_0),\qquad
 \sup_{a\in F_0}R_j(a)\longrightarrow0.
\]
For each coordinate vector $e_i$, taking $h=e_i/j$ gives
\[
 \sup_{a\in F_0}
 \big|j\big(\Gamma(a+e_i/j)-\Gamma(a)\big)-D\Gamma(a)e_i\big|
 \le\sup_{a\in F_0}R_j(a)\longrightarrow0.
\]
Each column of $D\Gamma$ is therefore a uniform limit of continuous
functions on $F_0$. In particular, $D\Gamma|_{F_0}$ is continuous.

By the Lebesgue density theorem we can choose a density point $X_0\in F_0$. Put
\[
 L=D\Gamma(X_0)=(A_q,A_\beta),\qquad \eta_0=\eta(X_0).
\]
Define $A_\eta:P_\R\to Y^*$ by
\[
 (A_\eta h)(y)=\operatorname{Re}\bigl((A_\beta h)(y)\bigr)
 \qquad(h\in P_\R,\ y\in Y).
\]
Since $X_0\notin\overline{\Omega}_P$, we have $\beta(X_0)\ne0$. As $a_*\in\Omega_P$, it follows from \eqref{eq:agreement} that $\eta_0(a_*)<\eta_0(p_{X_0})$. In particular, we have $\eta_0\ne0$.

Recall that $\widehat\beta(\eta(X))=\beta(X)$ for any $X\in\mathcal W$. In the sequel, we  replace $\eta$ by a mapping $\vartheta$ whose difference from $A_\eta$ has small Lipschitz constant. The following lemma implies the corresponding estimate for $\widehat\beta\circ\vartheta$ without differentiating $\widehat\beta$.

\begin{lemma}\label{lem:liftjet}
Given $\delta>0$, there exists a neighborhood $V_\delta$ of $\eta_0$ such that every Lipschitz map $\vartheta:A\to\mathcal V\cap V_\delta$ with $A\subset P_\R$ satisfies
\begin{equation}\label{eq:composition}
 \Lip(\widehat\beta\circ\vartheta-A_\beta)
 \le C\bigl(\delta+\Lip(\vartheta-A_\eta)\bigr),
\end{equation}
with the same constant $C$ for all $\delta>0$.
\end{lemma}
\begin{proof}
Let $\beta_0=\beta(X_0)$ and $B_h=\operatorname{Re}(A_\beta h)$ for $h\in P_\R$. We first estimate $B_h$ on the supporting faces of $\overline{\Omega}_P$.

Fix $z\in F_{\overline{\Omega}_P}(\beta_0)$. Since $\operatorname{Re}\beta(X)$ and $\operatorname{Re}\beta_0$ attain their maxima at $q(X)$ and $z$, respectively, we have
\[
 \operatorname{Re}\beta(X)(q(X)-z)\ge 0\ge
 \operatorname{Re}\beta_0(q(X)-z).
\]
Thus
\[
 \operatorname{Re}(\beta(X)-\beta_0)(q(X)-z)\ge0.
\]
Equality holds at $X=X_0$. Since the coefficient of $Dq(X_0)h$ is $\beta(X_0)-\beta_0=0$, by differentiating the left hand side at its minimum in the direction $h$, we obtain
\[
 B_h(q(X_0)-z)=0.
\]
We claim the following
\begin{equation}\label{eq:evaljet}
 |B_h(z-q(X_0))|\le\delta|h|
 \qquad(z\in F_{\overline{\Omega}_P}(\beta'))
\end{equation}
for $\beta'$ sufficiently close to $\beta_0$.
In fact, the map $z\mapsto\max_{|h|=1}|B_h(z-q(X_0))|$ is continuous and vanishes on $F_{\overline{\Omega}_P}(\beta_0)$. If $\beta'_j\to\beta_0$ and $z_j\in F_{\overline{\Omega}_P}(\beta'_j)$, then any limit point of $\{z_j\}$ belongs to this face. This follows by letting $j\to\infty$ along a convergent subsequence in $\operatorname{Re}\beta'_j(p-z_j)\le0$ for $p\in\overline{\Omega}_P$. By compactness, \eqref{eq:evaljet} follows for $|h|=1$ and hence for all $h$.

Now let $x_1,x_2\in A$, $h=x_2-x_1$ and $\eta_i=\vartheta(x_i)$. Put
\[
 \Delta\rho=\operatorname{Re}\bigl(\widehat\alpha(\eta_2)-\widehat\alpha(\eta_1)\bigr),
 \qquad R=\eta_2-\eta_1-A_\eta h.
\]
Take $p_i\in F_{\overline{\Omega}_Y}(\eta_i)\cap M_1$ as in Lemma~\ref{lem:lift}. Restrict $\Delta\rho$ to $P_\R$. Since $B_h|_Y=A_\eta h$, we have $(\Delta\rho-B_h)|_Y=R$. In view of the decomposition $P_\R=Y\oplus(T_{p_1}\cap P)$, it remains to estimate $(\Delta\rho-B_h)(u)$ for any unit vector $u\in T_{p_1}\cap P$. For such a vector we have
\[
 z_\pm=p_1\pm\sigma u\in F_{\overline{\Omega}_P}(\widehat\beta(\eta_1)),\qquad
 p_2\in F_{\overline{\Omega}_P}(\widehat\beta(\eta_2)).
\]
As $\widehat\beta$ is continuous at $\eta_0$ and $\widehat\beta(\eta_0)=\beta_0$, we may choose $V_\delta$ so that \eqref{eq:evaljet} holds for $z_\pm$ and $p_2$. Since $\Delta\rho(z_\pm-p_2)\le0$ by \eqref{eq:lift} and $p_2-p_1\in Y$, we get
\[
 \begin{aligned}
 \pm\sigma(\Delta\rho-B_h)(u)
 &= (\Delta\rho-B_h)(z_\pm-p_2)+R(p_2-p_1)\\
 &\le B_h(p_2-z_\pm)+R(p_2-p_1)\\
 &\le 2\delta|h|+\operatorname{diam}(\Omega)|R|.
 \end{aligned}
\]
The projections in the above decomposition are uniformly bounded by Lemma~\ref{lem:reflection}. Moreover, for any complex linear functional $\lambda$ on $P$ we have $\|\lambda\|=\|\operatorname{Re}\lambda\|$, as is seen by multiplying a unit vector by a complex number of modulus one. Therefore,
\[
 \|\widehat\beta(\eta_2)-\widehat\beta(\eta_1)-A_\beta h\|
 \le C(|R|+\delta|h|)
 \le C\bigl(\Lip(\vartheta-A_\eta)+\delta\bigr)|h|.
\]
\end{proof}

\subsection{Estimates for the averages}

We now take a ball $\mathcal U$ centered at $X_0$ with $\overline{4\mathcal U}\subset\mathcal W$. Here $\lambda\mathcal U$ denotes the ball with the same center and $\lambda$ times the radius of $\mathcal U$. The point $a$ in the following estimate must belong to $F_0$, whereas $y$ can be any point of $4\mathcal U$.

\begin{lemma}\label{lem:jets}
Let $\eps>0$, $\mathcal U=B_P(X_0,r_{\mathcal U})$ and $E=F_0\cap\CB_P(X_0,r_{\mathcal U}/2)$. If $r_{\mathcal U}$ is sufficiently small, then $\overline{4\mathcal U}\subset\mathcal W$ and
\begin{equation}\label{eq:jets}
 |f(y)-f(a)-A_f(y-a)|\le C\eps|y-a|
 \quad(a\in E,\ y\in4\mathcal U,\ f=q,\beta,\eta).
\end{equation}
Moreover, $E$ is compact and $X_0$ is a density point of $E$.
\end{lemma}
\begin{proof}
Choose $j$ so large that $\sup_{F_0}R_j\le\eps$. Since $X_0\in\mathcal W$ and $D\Gamma|_{F_0}$ is continuous at $X_0$, we may take $r_{\mathcal U}<1/(5j)$ such that
\[
 \overline{4\mathcal U}\subset\mathcal W,\qquad
 \|D\Gamma(a)-L\|\le\eps\quad(a\in E).
\]
For $a\in E$ and $y\in4\mathcal U$, $|y-a|\le |y-X_0|+|X_0-a|<5r_{\mathcal U}<1/j$. Therefore, we have
\[
 |\Gamma(y)-\Gamma(a)-L(y-a)|
 \le \big(R_j(a)+\|D\Gamma(a)-L\|\big)|y-a|
 \le 2\eps|y-a|.
\]
By applying this inequality to the two components of $\Gamma$ and using $\eta=\operatorname{Re}\beta|_Y$, we obtain \eqref{eq:jets}. Since $E$ coincides with $F_0$ near $X_0$, the latter is still a point of density of $E$.
\end{proof}

For $x\in\mathcal U$, we let $d(x)=\dist(x,E)$, and average $q$ and $\eta$ over $B_P(x,d(x))$ when $x\notin E$. To include the case $x\in E$,  we define a probability measure $\mu_x$ by the following
\begin{equation}\label{eq:kernel}
 \mu_x=
 \begin{cases}
   |B_P(x,d(x))|^{-1}\mathbf 1_{B_P(x,d(x))}\,dy,&x\notin E,\\
   \delta_x,&x\in E .
 \end{cases}
\end{equation}
For $f=q,\eta$, we denote $\bar f(x)=\int f(y)\,d\mu_x(y)$. 
As $X_0\in E$, we have $d(x)\le |x-X_0|$ and hence $\operatorname{supp}\mu_x\subset 2\mathcal U$. 
By using symmetry and the convexity of $\overline{\Omega}_P$, we obtain
\[
 \int y\,d\mu_x(y)=x,\qquad \bar q(x)\in\overline{\Omega}_P.
\]

\begin{lemma}\label{lem:avg}
For $f=q,\eta$, it hold that $\bar f=f$ on $E$. 
Moreover,
\begin{equation}\label{eq:avgLip}
 \Lip(\bar q-A_q)+\Lip(\bar\eta-A_\eta)\le C\eps.
\end{equation}
\end{lemma}
\begin{proof}
The first assertion follows from $\mu_x=\delta_x$ for $x\in E$. For the second, let $x,x'\in\mathcal U$ and assume that $d_0=d(x)\ge d(x')$. We put $h=|x-x'|$ and take $a\in E$ such that $|x-a|=d_0$.

Let $g=f-A_f$. Since the average of a linear mapping over a ball is its value at the center, we obtain the following
\[
 (\bar f-A_f)(x)-(\bar f-A_f)(x')
 =\int \bigl(g(y)-g(a)\bigr)\,d(\mu_x-\mu_{x'})(y).
\]
For $y$ in either support, $|y-a|\le 2d_0+h$. If $h\ge d_0$, by \eqref{eq:jets}, we have $|g(y)-g(a)|\le C\eps h$. This implies the desired estimate.
Suppose now that $h<d_0$. Since $d_0-h\le d(x')\le d_0$, we have
\[
 B_P(x',d_0-h)\subset B_P(x,d_0)\cap B_P(x',d(x')).
\]
Thus we may subtract the measure
\[
 \frac{\mathbf 1_{B_P(x',d_0-h)}(y)}{|B_P(x,d_0)|}\,dy
\]
from both $\mu_x$ and $\mu_{x'}$. Each remaining measure is nonnegative and has mass
\[
 1-\left(1-\frac h{d_0}\right)^N\le \frac{Nh}{d_0}.
\]

On the other hand, \eqref{eq:jets} implies that $|g(y)-g(a)|\le C\eps d_0$ on both supports. Consequently,
\[
 \big|(\bar f-A_f)(x)-(\bar f-A_f)(x')\big|
 \le 2C\eps d_0\,\frac{Nh}{d_0}\le C'\eps |x-x'|.
\]
Taking $f=q$ and $f=\eta$ gives \eqref{eq:avgLip}.
\end{proof}

\subsection{A correction of the averaged functional}

It is not clear whether $\bar\eta(x)$ attains its maximum on $\overline{\Omega}_Y$ at a point of $M_1$. To see how to modify $\bar\eta(x)$, we first estimate the difference between its maximum and its value at $p_x$.

For convenience, denote $q_y=q(y)$, $\beta_y=\beta(y)$, $\eta_y=\eta(y)$ and $\alpha_y^0=\widehat\alpha(\eta_y)$ for $y\in\mathcal W$. For $p\in\overline\Omega$ let
\[
 \mathcal D_y(p)=h_0(\eta_y)-\operatorname{Re}\alpha_y^0(p),\qquad
 D_\mu(p)=\int\mathcal D_y(p)\,d\mu(y),
\]
where $\mu$ is a probability measure on $\mathcal W$. By \eqref{eq:agreement} both functions of $p$ are affine and nonnegative. In particular, for $p\in\overline{\Omega}_Y$ we have
\[
 \bar\eta(x)(p-p_x)=D_{\mu_x}(p_x)-D_{\mu_x}(p)\le D_{\mu_x}(p_x).
\]

\begin{lemma}\label{lem:deficit}
For $y,z\in\mathcal W$ we have
\begin{equation}\label{eq:deficit}
 0\le\mathcal D_y(q_z)\le\tfrac14|y-z|^2.
\end{equation}
For $x\in\mathcal U$ this gives
\begin{equation}\label{eq:avgdeficit}
 D_{\mu_x}(q_x)\le\tfrac14 d(x)^2,\qquad
 D_{\mu_x}(p_x)\le\tfrac12 d(x)^2.
\end{equation}

\end{lemma}
\begin{proof}
Let $u=q_y-q_z$ and $v'=v(y)-v(z)$. Since $\mathcal D_y(q_y)=\mathcal D_z(q_z)=0$ and $u+v'=y-z$, it follows from \eqref{eq:agreement} that
\[
 \mathcal D_y(q_z)+\mathcal D_z(q_y)
 =\operatorname{Re}(\beta_y-\beta_z)(u)
 =\pair{u}{v'}
 =\tfrac14\bigl(|y-z|^2-|u-v'|^2\bigr),
\]
which implies \eqref{eq:deficit} by the nonnegativity of $\mathcal D_z(q_y)$. Taking $z=x$ and integrating with respect to $\mu_x$, we get $D_{\mu_x}(q_x)\le d(x)^2/4$.

On the other hand, Lemma~\ref{lem:reflection} gives $2q_x-p_x\in\overline{\Omega}_P$. Thus
\[
 D_{\mu_x}(p_x)=2D_{\mu_x}(q_x)-D_{\mu_x}(2q_x-p_x)\le2D_{\mu_x}(q_x),
\]
which proves the second inequality in \eqref{eq:avgdeficit}.
\end{proof}

\begin{lemma}\label{lem:repair}
Let $\ell$ and $\gamma$ be as in \eqref{eq:sep} and choose $K_c$ with $K_c\gamma>1/2$. Then the functional
\[
 \widetilde\eta(x)=\bar\eta(x)+K_c d(x)^2\ell
\]
belongs to $\mathcal V$ on $\mathcal U$, equals $\eta$ on $E$ and satisfies $\Lip(\widetilde\eta-\bar\eta)\le2K_c|\ell|\sup_{\mathcal U}d$. For $x\in\mathcal U\setminus E$, every maximizer $b_x$ of $\widetilde\eta(x)$ on $\overline{\Omega}_Y$ lies in $M_1$ and satisfies $D_{\mu_x}(b_x)\le Cd(x)^2$.
\end{lemma}
\begin{proof}
Let $x\in\mathcal U\setminus E$ and suppose that $\widetilde\eta(x)$ attains its maximum at $b_x\in\overline{\Omega}_Y$. Since $\widetilde\eta(x)(b_x-p_x)\ge0$, by the definition of $\widetilde\eta$ and \eqref{eq:avgdeficit} we have
\[
 \begin{aligned}
 0\le D_{\mu_x}(b_x)
 &=D_{\mu_x}(p_x)+K_c d(x)^2\ell(b_x-p_x)-\widetilde\eta(x)(b_x-p_x)\\
 &\le \bigl(\tfrac12+K_c\ell(b_x-p_x)\bigr)d(x)^2
 \end{aligned}
\]
and hence $D_{\mu_x}(b_x)\le Cd(x)^2$ by the boundedness of $\Omega$. If $b_x\notin V_0$, then \eqref{eq:sep} implies
\[
 0\le D_{\mu_x}(b_x)\le(1/2-K_c\gamma)d(x)^2<0,
\]
a contradiction. Thus every maximum point belongs to $V_0$. Since $a_*\in\Omega_Y\setminus V_0$, the functional $\widetilde\eta(x)$ cannot be zero. Consequently $b_x\in\partial\Omega\cap V_0\subset M_1$, which implies $\widetilde\eta(x)\in\mathcal V$.

For $x\in E$, we have $\widetilde\eta(x)=\bar\eta(x)=\eta(x)\in\mathcal V$ by Lemma~\ref{lem:separate}. Finally, since $|d(x)-d(x')|\le|x-x'|$, we get $\Lip(d^2)\le2\sup_{\mathcal U}d$, as desired.
\end{proof}

\begin{proposition}\label{prop:completed}
For $\widetilde\eta$ as above set
\begin{equation}\label{eq:correct}
 \alpha(x)=\widehat\alpha(\widetilde\eta(x)),\qquad
 Z(x)=\alpha(x)|_P,\qquad \xi(x)=\alpha(x)(e_0).
\end{equation}
Then $\alpha,Z,\xi$ and $h_{\overline\Omega}(\alpha)=h_0(\widetilde\eta)$ are Lipschitz on $\mathcal U$. For $G=(\bar q,Z)$ we have
\begin{equation}\label{eq:completed}
 G|_E=\Gamma|_E,\qquad \Lip(G-L)\text{ can be made arbitrarily small}.
\end{equation}
The linear map $L=D\Gamma(X_0)$ stays fixed as $\mathcal U$ shrinks.
\end{proposition}
\begin{proof}
The Lipschitz continuity follows from Lemmas~\ref{lem:lift}, \ref{lem:avg} and~\ref{lem:repair}, since $\Lip h_0\le\max_{p\in\overline{\Omega}_Y}|p|$. For $x\in E$ we have $\bar q(x)=q(x)$ and $Z(x)=\widehat\beta(\eta(x))=\beta(x)$ by \eqref{eq:agreement}.

It remains to estimate $\Lip(G-L)$. Applying \eqref{eq:avgLip} and Lemma~\ref{lem:repair}, we have
\[
 \Lip(\widetilde\eta-A_\eta)\le C\eps+2K_c|\ell|r_{\mathcal U}.
\]
Since $\widetilde\eta(X_0)=\eta_0$ and $\Lip\widetilde\eta$ is bounded independently of $r_{\mathcal U}$, for any $\delta>0$ we can take $r_{\mathcal U}$ small enough that $\widetilde\eta(\mathcal U)\subset V_\delta$. By \eqref{eq:composition} with $\vartheta=\widetilde\eta$ and \eqref{eq:avgLip}, we obtain
\[
 \Lip(G-L)\le \Lip(\bar q-A_q)+\Lip(Z-A_\beta)
 \le C(\delta+\eps+r_{\mathcal U}).
\]
Fix $N+1<p<\infty$. Since $L$ and $K_c$ are fixed, to meet the bounds on $\Lip(G-L)$ required in Sections~\ref{sec:bishop} and~\ref{sec:bidisc}, we need only choose $\delta,\eps$ sufficiently small and then decrease $r_{\mathcal U}$.
\end{proof}

\subsection{An estimate for the directions of the discs}

\begin{lemma}\label{lem:compare}
Let $x\in\mathcal U$ and $0<\rho\le3r_{\mathcal U}$ with $\rho\ge d(x)$. Denote by $\mu$ the normalized Lebesgue measure on $B_P(x,\rho)$. For $\eps$ sufficiently small, we have
\begin{equation}\label{eq:detect}
 \int|\beta_y(u)|\,d\mu(y)\ge c\rho|u|\qquad(u\in P).
\end{equation}
If $p_i+s(e_0+w_i)\in\overline\Omega$ for $|s|\le r_0$ and $w_i\in P$, $i=1,2$, then
\begin{equation}\label{eq:compare}
 |w_1-w_2|\le \frac{C}{\rho}\bigl(D_\mu(p_1)+D_\mu(p_2)\bigr).
\end{equation}
Moreover, both bounds are uniform in $x,\rho$.
\end{lemma}
\begin{proof}
In order to estimate the integral in \eqref{eq:detect}, we compare the values of $\beta$ at two points symmetric with respect to $x$. Let $\mathbb B$ be the unit ball in $P_\R$ and take $a\in E$ with $|x-a|=d(x)$. Since $d(x)\le\rho\le3r_{\mathcal U}$, for $z\in\mathbb B$, we have $x\pm\rho z\in4\mathcal U$ and
\[
 |x\pm\rho z-a|\le d(x)+\rho\le2\rho.
\]
By applying \eqref{eq:jets} at $a$ to these two points and taking the difference, we get
\[
 \beta_{x+\rho z}-\beta_{x-\rho z}=2\rho A_\beta z+O(\eps\rho).
\]
Note that the substitutions $y=x+\rho z$ and $y=x-\rho z$ imply the same average. After adding the two expressions and using the above equality, we obtain
\[
 \begin{aligned}
 \int|\beta_y(u)|\,d\mu(y)
 &\ge\frac1{2|\mathbb B|}\int_{\mathbb B}
     |(\beta_{x+\rho z}-\beta_{x-\rho z})(u)|\,dz\\
 &\ge \rho\left(\frac1{|\mathbb B|}\int_{\mathbb B}|(A_\beta z)(u)|\,dz-C\eps|u|\right).
 \end{aligned}
\]
For $|u|=1$, we know that the last average is positive. 
Otherwise, $(A_\beta z)(u)=0$ for every $z\in\mathbb B$ by the continuity and hence for all $z\in P_\R$. 
As the image of $A_\beta$ spans $P^*$ over $\C$ by Lemma~\ref{lem:minty} and the choice of $X_0$, it is impossible. 
Then by the compactness, we have
\[
 2c:=\min_{|u|=1}\frac1{|\mathbb B|}\int_{\mathbb B}|(A_\beta z)(u)|\,dz>0 .
\]
Here the constant $c$ depends only on $A_\beta$. By taking $C\eps<c$, we get \eqref{eq:detect} by homogeneity.

To prove \eqref{eq:compare}, we take the points $p_1+s(e_0+w_1)$ and $p_2-s(e_0+w_2)$ on the two discs, where $|s|\le r_0$. By applying the supporting functional $\operatorname{Re}\alpha_y^0$ to these points and adding the inequalities, we have
\[
 \operatorname{Re}\bigl(s\beta_y(w_1-w_2)\bigr)
 \le\mathcal D_y(p_1)+\mathcal D_y(p_2),
\]
since the terms containing $e_0$ cancel and $\alpha_y^0|_P=\beta_y$. After taking the maximum over $|s|\le r_0$, we then obtain
\[
 r_0|\beta_y(w_1-w_2)|\le\mathcal D_y(p_1)+\mathcal D_y(p_2).
\]
By integrating the two sides with respect to $\mu$ and applying \eqref{eq:detect} to $u=w_1-w_2$, then we obtain \eqref{eq:compare}.
\end{proof}

Recall that $\alpha(x)=\widehat\alpha(\widetilde\eta(x))$. If $x\in E$, take $b_x=q_x$. Otherwise, we choose $b_x$ at which $\widetilde\eta(x)$ attains its maximum on $\overline{\Omega}_Y$. By \eqref{eq:agreement} in the first case and Lemmas~\ref{lem:repair} and~\ref{lem:lift} in the second, we have
\[
 b_x\in P\cap M_1,\qquad \operatorname{Re}\alpha(x)(b_x)=h_{\overline\Omega}(\alpha(x)).
\]

We call $e_0+w$, $w\in P$, an \emph{admissible direction} at $b$ if
\[
 b+s(e_0+w)\in\overline\Omega\qquad (|s|\le r_0),
\]
where $r_0$ is the fixed radius in \eqref{eq:plaque}. Choose admissible directions $W_x=e_0+w_x$ at $b_x$ and $W_y^0=e_0+w_y^0$ at $q_y$. The following estimate holds for every such choice.

\begin{lemma}\label{lem:directions}
For any $x\in\mathcal U$ and $y\in 2\mathcal U$, we have
\begin{equation}\label{eq:directions}
 |w_x-w_y^0|\le C\bigl(d(x)+|x-y|\bigr).
\end{equation}
In particular, the normalized direction $W_x^0$ is uniquely determined for $x\in E$ and $x\mapsto W_x^0$ is Lipschitz on $E$.
\end{lemma}
\begin{proof}
We first compare $w_x^0$ and $w_y^0$. Let $0<\rho\le3r_{\mathcal U}$ be such that $\rho\ge\max\{d(x),|x-y|\}$. For $z\in B_P(x,\rho)$, we have $|z-y|\le |z-x|+|x-y|\le 2\rho$. Hence, by \eqref{eq:deficit},
\[
 \mathcal D_z(q_x)\le \tfrac14|z-x|^2\le\rho^2/4,\qquad
 \mathcal D_z(q_y)\le \tfrac14|z-y|^2\le\rho^2 .
\]
After averaging over $B_P(x,\rho)$ and applying \eqref{eq:compare}, we then get
\[
 |w_x^0-w_y^0|\le C\rho.
\]
If $x=y\in E$, the two directions at $q_x$ can be chosen independently. 
Letting $\rho\to0$, we get the two directions coincide. 
In all other cases, we may take $\rho=\max\{d(x),|x-y|\}$. This proves \eqref{eq:directions} for $x\in E$, because $b_x=q_x$ in this case.

For $x\notin E$ it remains to estimate $|w_x-w_x^0|$. Here we take $\rho=d(x)>0$ so that the measure in Lemma~\ref{lem:compare} is precisely $\mu_x$. By \eqref{eq:compare}, Lemma~\ref{lem:repair} and \eqref{eq:avgdeficit},
\[
 |w_x-w_x^0|\le \frac{C}{d(x)}\bigl(D_{\mu_x}(b_x)+D_{\mu_x}(q_x)\bigr)
 \le Cd(x).
\]
Combining the above two estimates gives \eqref{eq:directions}. For $x,y\in E$ it reduces to $|W_x^0-W_y^0|\le C|x-y|$, which completes the proof.
\end{proof}

\section{Construction of the central disc}\label{sec:bishop}

In this section we construct the disc $F(\cdot,0)$ in Theorem~\ref{thm:geom}. Recall that $X_0$ is a point of density of $E$ and $G=(\bar q,Z)=\Gamma$ on $E$. Since $\det_\C D\Gamma(X_0)\ne0$, the complex linear extension $L_\C:\C^N\to P\times P^*$ of $L=D\Gamma(X_0)$ is invertible. By Proposition~\ref{prop:completed}, $\Lip(G-L)$ can be taken arbitrarily small.

Take two disjoint open arcs on $\partial\D$. Let $\psi$ be a nonnegative smooth function on $\partial\D$ which vanishes on the first arc $I$ and is positive on the other one. For $t>0$ and $h_{\rm in}=a_*-q_0$, put
\begin{equation}\label{eq:displaced}
 \begin{aligned}
 \tau(x,\theta)&=t\bigl(d(x)+\psi(e^{i\theta})\bigr),\\
 G_\theta^t(x)&=\bigl(\bar q(x)+\tau(x,\theta)h_{\rm in},Z(x)\bigr).
 \end{aligned}
\end{equation}
For $t$ sufficiently small we have $0\le\tau<1$. Note that $G_\theta^t(x)=(q(x),\beta(x))$ if $x\in E$ and $e^{i\theta}\in I$. We shall choose a curve $x(\theta)$ such that $x(\theta)\in E$ on a subset of $I$ of positive measure. The two terms in $\tau$ will be used separately in the proof of Proposition~\ref{prop:inside}.

\subsection{The Bishop equation}
\begin{lemma}\label{lem:bishopfamily}
Let $A\subset\subset A^+\subset\subset\mathcal U$ be concentric balls and let $N+1<p<\infty$. Suppose that $\Lip(G-L)$ is sufficiently small depending on $p$ and $L$. Then, for $t>0$ sufficiently small, there exists a continuous mapping $(c,e^{i\theta})\mapsto U_c(\theta)$ from $\R^N\times\partial\D$ to $\R^N$ such that
\begin{align}
 \|U_c-c\|_{W^{1,p}(\partial\D)}&\le Ct,\label{eq:bishopest}\\
 \|U_c-U_{c'}\|_{L^p(\partial\D)}&\le C|c-c'|.\label{eq:paramest}
\end{align}
Moreover, for any $c\in\overline A$ we have $U_c(\partial\D)\subset A^+$, and there exists a holomorphic mapping $(Q_c,B_c):\D\to P\times P^*$ continuous on $\overline\D$ such that
\[
 (Q_c,B_c)(e^{i\theta})=G_\theta^t(U_c(\theta)).
\]
\end{lemma}
\begin{proof}
Let $b=L_\C^{-1}(h_{\rm in},0)$ and $g_t(x)=L_\C^{-1}G(x)-x+td(x)b$. Since $\Lip d\le1$ and $L_\C x=Lx$ for $x\in\R^N$, then the following hold
\[
 L_\C^{-1}G_\theta^t(x)=x+g_t(x)+t\psi(e^{i\theta})b,\qquad
 \Lip g_t\le\|L_\C^{-1}\|\Lip(G-L)+t|b|
\]
on $\overline{A^+}$.
By composing $g_t$ with the nearest point projection onto $\overline{A^+}$, we extend it to $\R^N$ with the same Lipschitz constant.

Denote by $\Hh$ the Hilbert transform on $\partial\D$ with Fourier multiplier $-i\operatorname{sgn}(k)$ and $\Hh1=0$. For $f\in L^p(\partial\D,\C^N)$, we let
\[
 \mathcal A f=\operatorname{Re}f+\Hh(\operatorname{Im}f).
\]
Here and below we use normalized arc length on $\partial\D$. By the $L^p$ boundedness of $\Hh$ \cite{Pic,Katznelson}, we can choose $\Lip(G-L)$ sufficiently small and then take $t$ small enough such that $\kappa=\|\mathcal A\|\Lip g_t<1/2$.

Following the idea of Bishop \cite{Bishop}, for each $c\in\R^N$
we consider the equation
\begin{equation}\label{eq:bishop}
 U_c=c-\mathcal A\bigl[g_t(U_c)-g_t(c)+t\psi b\bigr].
\end{equation}
The right hand side is a contraction on $L^p(\partial\D,\R^N)$ with Lipschitz constant at most $\kappa$. Hence \eqref{eq:bishop} has a unique solution $U_c$. The reason for subtracting $g_t(c)$ in \eqref{eq:bishop} is that we then have
\[
 \|U_c-c\|_p\le\kappa\|U_c-c\|_p+t\|\mathcal A(\psi b)\|_p.
\]
Thus, independently of $c$,
\[
 (1-\kappa)\|U_c-c\|_p\le t\|\mathcal A(\psi b)\|_p\le Ct.
\]

We now estimate the differences in $c$ and $\theta$. Let $v\in\R^N$, $s\in\R$ and put $D_{v,s}=\|U_{c+v}(\cdot+s)-U_c\|_p$. Since the Hilbert transform commutes with rotations, subtracting the two equations at $(c+v,\theta+s)$ and $(c,\theta)$, we obtain
\[
 \begin{aligned}
 D_{v,s}
 &\le |v|+\kappa(D_{v,s}+|v|)
       +t\|\mathcal A\|\,|b|\,\|\psi(\cdot+s)-\psi\|_p,\\
 (1-\kappa)D_{v,s}&\le (1+\kappa)|v|+Ct|s|.
 \end{aligned}
\]
By taking $s=0$, we obtain \eqref{eq:paramest}. On the other hand, after taking $v=0$, we then have $D_{0,s}\le Ct|s|$. Moreover, the difference quotient characterization of $W^{1,p}$ implies that $\|\partial_\theta U_c\|_p\le Ct$. This proves \eqref{eq:bishopest}. By the Sobolev embedding theorem,
\[
 \|U_c-c\|_\infty+[U_c]_{C^{0,1-1/p}}\le Ct.
\]
In particular, $U_c(\partial\D)\subset A^+$ for $c\in\overline A$ if $Ct<\dist(\overline A,\partial A^+)$. If $c_j\to c$, then $U_{c_j}\to U_c$ in $L^p$ by \eqref{eq:paramest}. By the above H\"older estimate, the convergence is uniform. Therefore, $U_c(\theta)$ is continuous in $(c,\theta)$.

It remains to show that $G_\theta^t(U_c(\theta))$ is the boundary trace of a holomorphic disc. For $c\in\overline A$, let
\[
 f_c=U_c+g_t(U_c)+t\psi b=L_\C^{-1}G_\theta^t(U_c).
\]
By \eqref{eq:bishop}, $\mathcal A f_c=c+\operatorname{Re}g_t(c)$ is constant. By comparing the Fourier coefficients for $k\ne0$, we obtain
\[
 \widehat f_c(k)=i(1+\operatorname{sgn}(k))\,\widehat{\operatorname{Im}f_c}(k).
\]
Consequently, $\widehat f_c(k)=0$ for $k<0$. Since $f_c$ is continuous, its Poisson integral is holomorphic in $\D$ and continuous on $\overline\D$. After denoting this integral by $\Pois[f_c]$, we obtain the desired disc $(Q_c,B_c)=L_\C\Pois[f_c]$.
\end{proof}

\subsection{Choice of the parameter}
\begin{proposition}\label{prop:attached}
Let $U_1$ be a neighborhood of $X_0$ in $\mathcal U$. For each sufficiently small $t>0$ we can find a continuous curve $x:\partial\D\to U_1$ and a holomorphic disc $(Q,B):\D\to P\times P^*$ extending continuously to $\overline\D$ such that
\begin{equation}\label{eq:mixedtrace}
 \begin{aligned}
 Q(e^{i\theta})&=\bar q(x(\theta))+\tau(x(\theta),\theta)h_{\rm in},\\
 B(e^{i\theta})&=Z(x(\theta)).
 \end{aligned}
\end{equation}
Here $x(\theta)$ denotes $x(e^{i\theta})$. Moreover, we can choose $x$ such that the set
\begin{equation}\label{eq:contact}
 J=\{e^{i\theta}\in I:x(\theta)\in E\}
\end{equation}
has positive angular measure. At every point of $J$ we then have $Q(e^{i\theta})=q(x(\theta))\in M$.
\end{proposition}
\begin{proof}
Take $A=B(X_0,R)$ and $A^+=B(X_0,2R)$ with $\overline{A^+}\subset U_1$. Since $X_0$ is a point of density of $E$, we have $|E_1|>0$, where $E_1=E\cap\CB(X_0,R/2)$.

For the family given by Lemma~\ref{lem:bishopfamily}, it suffices to find one $c\in A$ such that $U_c(\theta)\in E_1$ on a subset of $I$ of positive measure. Identifying $I$ with an interval of angles, we consider the mapping
\[
 T:A\times I\longrightarrow\R^{N+1},\qquad T(c,\theta)=(U_c(\theta),\theta).
\]

We first show that $T\in W^{1,p}(A\times I,\R^{N+1})$. Let $e_j$ be the $j$-th coordinate vector of $\R^N$. By taking $c'=c+he_j$ in \eqref{eq:paramest} and integrating with respect to $c$, we obtain the following
\[
 \int_A\int_I
 \left|\frac{U_{c+he_j}(\theta)-U_c(\theta)}{h}\right|^p
 \,d\theta\,dc\le C|A|
\]
for $h\ne0$.
Let $h\to0$ and take a weakly convergent subsequence in $L^p(A\times I)$. After testing against $\varphi\in C_c^\infty(A\times I)$ and using $\bigl(\varphi(c-he_j,\theta)-\varphi(c,\theta)\bigr)/h\to-\partial_{c_j}\varphi(c,\theta)$, we see that the weak limit is $\partial_{c_j}U_c$. For the angular variable, we use the inequality $D_{0,s}\le Ct|s|$ from the proof of Lemma~\ref{lem:bishopfamily}. By taking the $p$-th power and integrating over $A$, we then get
\[
 \int_A\int_I
 \left|\frac{U_c(\theta+s)-U_c(\theta)}{s}\right|^p
 \,d\theta\,dc\le Ct^p|A|\qquad(s\ne0).
\]
Here $\theta+s$ is taken modulo $2\pi$. After  testing against $\varphi$ as above, then we obtain $\partial_\theta U_c(\theta)\in L^p(A\times I)$ in the joint variables $(c,\theta)$. This proves the assertion. Since $T$ is continuous and $p>N+1$, by \cite[Proposition~2.4(ii)]{BMT}, $T$ has Lusin's property~\textup{(N)}, i.e., it maps sets of measure zero to sets of measure zero.

Next we prove that $E_1\times I\subset T(A\times I)$. By \eqref{eq:bishopest} we may take $t$ so small that $\|U_c-c\|_\infty\le Ct<R/2$ for $c\in\overline A$. Fix $(y,\theta)\in E_1\times I$. For any $c\in\overline A$ we have
\[
 |y+c-U_c(\theta)-X_0|\le |y-X_0|+|c-U_c(\theta)|\le R/2+Ct<R.
\]
Thus $c\mapsto y+c-U_c(\theta)$ maps $\overline A$ continuously into $A$. By Brouwer's fixed point theorem there exists $c\in A$ such that $y+c-U_c(\theta)=c$, which implies $T(c,\theta)=(y,\theta)$.

Let $S=T^{-1}(E_1\times I)$. If $|S|=0$, then by property~\textup{(N)} we have $|E_1\times I|=|T(S)|=0$, a contradiction. Hence by Fubini's theorem,
\[
 0<|S|=\int_A|\{\theta\in I:U_c(\theta)\in E_1\}|\,dc .
\]
Choose $c\in A$ for which the integrand is positive. Taking $x(\theta)=U_c(\theta)$ and $(Q,B)=(Q_c,B_c)$, we obtain \eqref{eq:mixedtrace}. Since $E_1\subset E$, we have $|J|>0$. For $e^{i\theta}\in J$, $d(x(\theta))=\psi(e^{i\theta})=0$ and $\bar q(x(\theta))=q(x(\theta))$. Therefore, we get $Q(e^{i\theta})=q(x(\theta))\in M$ as desired.
\end{proof}

\section{Proofs of the main results}\label{sec:bidisc}
Proposition~\ref{prop:attached} implies that the first component $Q$ of the disc $(Q,B)$ takes its boundary values in $M$ on a set of positive measure. In order to prove Theorem~\ref{thm:geom}, it remains to find a holomorphic mapping $V:\D\to P$ such that
\[
 Q(\zeta)+s(e_0+V(\zeta))\in\Omega\qquad(\zeta\in\D,\ |s|<r)
\]
for some $r>0$. For this purpose we shall use the second component $B$.

\subsection{A differential identity for the supporting covectors} 
Recall that $\operatorname{im} A_\beta$ spans $P^*$ over $\C$. Now we choose $n_0$ vectors in $P_\R$ whose images under $A_\beta$ form a complex basis of $P^*$ and denote their real span by $S$. 

We apply Gram--Schmidt to these vectors with respect to the original real inner product on $P_\R$, and let $e_1,\ldots,e_{n_0}$ be the resulting orthonormal basis of $S$. Since $A_\beta$ is real linear, the same real change of basis acts on the images under $A_\beta$.
As its matrix is invertible over $\C$ as well, we know $A_\beta e_1,\ldots,A_\beta e_{n_0}$ form a complex basis of $P^*$.
In these coordinates,
\[
 A_\beta u=(u_1,\ldots,u_{n_0})\quad\text{for}\quad
 u=\sum_{j=1}^{n_0}u_je_j\in S,\qquad u_j\in\R.
\]
Under the identification $S\simeq\R^{n_0}$, we may write $A_\beta u=u$.

On the parameter space $P_\R$, we retain the original Euclidean norm and take $S^\perp$ with respect to the original inner product. 
For the values of $Z$ in $P^*$ and for the direction vectors in $P$, we use the Euclidean coordinate norms with respect to the basis just chosen and its dual basis, respectively. 
Note that when $L$ and $S$ are chosen, both bases can be fixed.

For $x\in\mathcal U$, let $H_0(x)=h_{\overline\Omega}(\alpha(x))=h_0(\widetilde\eta(x))$. Take $b_x=q_x$ if $x\in E$ and $b_x\in F_{\overline{\Omega}_Y}(\widetilde\eta(x))$ otherwise. As in Lemma~\ref{lem:directions}, $b_x\in P$ is a point of contact of $\alpha(x)$. Thus for any admissible direction $e_0+w_x$ at $b_x$, we have
\[
 H_0(x)=\operatorname{Re}Z(x)(b_x),\qquad
 b_x+s(e_0+w_x)\in\overline{\Omega}\quad (|s|\le r_0).
\]

\begin{lemma}\label{lem:identity}
Suppose that $g$ is a Lipschitz mapping from a domain in a Euclidean space into $\mathcal U$. Put $w_g(a)=w_{g(a)}$. Then almost everywhere in this domain,
\begin{equation}\label{eq:identity}
 d(\xi\circ g)=-\sum_{j=1}^{n_0}(w_g)_j\,d(Z_j\circ g).
\end{equation}
More precisely, at any point where $\xi\circ g$, $Z\circ g$ and $H_0\circ g$ are differentiable, \eqref{eq:identity} holds for all admissible directions at $b_{g(a)}$.
\end{lemma}
\begin{proof}
Let $a$ be such a point and put $x=g(a)$. For any $a'$ in the domain of $g$ and $|s|\le r_0$, it follows from the definition of $H_0$ that
\[
 \operatorname{Re}\alpha(g(a'))\bigl(b_x+s(e_0+w_x)\bigr)\le H_0(g(a')).
\]
Taking the maximum over $|s|\le r_0$ and using \eqref{eq:correct}, we obtain
\[
 r_0|\xi(g(a'))+Z(g(a'))(w_x)|
 \le H_0(g(a'))-\operatorname{Re}Z(g(a'))(b_x).
\]
Note that the right-hand side vanishes at $a'=a$. Since it attains its minimum there, its differential at $a$ is zero. Hence
\[
 \xi(g(a'))+Z(g(a'))(w_x)=o(|a'-a|).
\]
Keeping $w_x$ fixed and taking the differential at $a$, we get \eqref{eq:identity}.
\end{proof}

On $\C\times P^*$, with coordinates $(\xi',z')$, introduce the forms
\[
 \omega_0=dz'_1\wedge\cdots\wedge dz'_{n_0},
 \qquad
 \omega_j=(-1)^j d\xi'\wedge dz'_{\widehat j}
 \quad(1\le j\le n_0),
\]
where $dz'_{\widehat j}$ denotes the exterior product of the $dz'_k$ in increasing order with $dz'_j$ omitted. Let $\iota_g=(\xi,Z)\circ g$. Taking the exterior product of both sides of \eqref{eq:identity} with the differentials $d(Z_k\circ g)$, $k\ne j$, we obtain
\begin{equation}\label{eq:wedge}
 \iota_g^*\omega_j=(w_g)_j\,\iota_g^*\omega_0 .
\end{equation}
Moreover, for any entire function $K$ on $P^*$, we have
\[
 \iota_g^*d(K\omega_j)=\iota_g^*(dK\wedge\omega_j)=0
 \quad\text{a.e.}\qquad (1\le j\le n_0).
\]
Indeed, by \eqref{eq:identity} all the $n_0+1$ factors belong to the span of $d(Z_k\circ g)$, $1\le k\le n_0$. For $j=0$, $K\omega_0$ is a holomorphic form of top degree on $P^*$ and hence is closed.

In applying Stokes' theorem below, we use Lemma~\ref{lem:identity} also for the restriction of $g$ to each face in local coordinates. A set of measure zero in the cylinder may contain a whole face.

\subsection{Gaussian approximation of the directions of the discs}
We now apply the method of Baouendi and Tr\`eves \cite{BTrev} to approximate the directions of the affine discs. For $x=X_0+u+y$, where $u\in S$ and $y\in S^\perp$, put
\[
 Z_y(u)=Z(X_0+u+y),\qquad \iota_y(u)=(\xi,Z)(X_0+u+y).
\]
Let $L_Z=\Lip Z$ and $0<\eps\le1/8$. Since $A_\beta u=u$ for $u\in S$, it follows from \eqref{eq:completed} that, by choosing $\Lip(G-L)$ sufficiently small, we obtain
\begin{equation}\label{eq:slicebound}
 \Lip_u(Z_y-u)\le\eps,\qquad |Z_y(u)-Z_{y'}(u)|\le L_Z|y-y'|.
\end{equation}
Choose $\rho,\rho_\perp>0$ sufficiently small such that $L_Z\rho_\perp\le3\rho/32$ and $X_0+u+y\in\mathcal U$ whenever $|u|\le\rho$, $|y|\le\rho_\perp$. Let $U_0=\overline B(0,\rho)\subset S$ and
\[
 \mathcal U_{\rm in}=\{X_0+u+y:|u|<\rho/4,\ |y|<\rho_\perp\}.
\]
For $\lambda>0$ and $z,z'\in P^*$ put
\[
 K_{\lambda,z}(z')=e^{-\lambda\sum_k(z'_k-z_k)^2},
 \qquad c_\lambda=(\lambda/\pi)^{n_0/2}.
\]
We first consider the case $y=0$ and define a mapping $V_\lambda:P^*\to P$ by
\begin{equation}\label{eq:gauss}
 (V_\lambda)_j(z)=c_\lambda\int_{U_0}\iota_0^*(K_{\lambda,z}\omega_j),
  \qquad 1\le j\le n_0.
\end{equation}
For any fixed $\lambda>0$, the coefficients of $\iota_0^*\omega_j$ are bounded almost everywhere on $U_0$. Since $Z_0(U_0)$ is compact, we can differentiate $K_{\lambda,z}(z')$ with respect to $z$ under the integral sign in \eqref{eq:gauss}. Thus $V_\lambda$ is entire.

To estimate $V_\lambda$ at $z=Z(x)$, write $x=X_0+u_0+y_0$. Note that $Z_{y_0}(u_0)=z$, whereas $Z_0(u_0)$ need not be equal to $z$. We shall replace the integral over the slice $y=0$ by the one over $y=y_0$ and estimate the error.

\begin{lemma}\label{lem:gaussshift}
Let $x=X_0+u_0+y_0\in\mathcal U_{\rm in}$ and $z=Z_{y_0}(u_0)$. There exists $c>0$ such that the following holds
\[
 (V_\lambda)_j(z)=c_\lambda\int_{U_0}\iota_{y_0}^*(K_{\lambda,z}\omega_j)
        +O(e^{-c\lambda})
\]
uniformly in $x$ as $\lambda\to\infty$ for $1\le j\le n_0$, and
\[
 M_\lambda(x):=c_\lambda\int_{U_0} \iota_{y_0}^*(K_{\lambda,z}\omega_0)
 =1+O(e^{-c\lambda}).
\]
\end{lemma}
\begin{proof}
Put $v=u-u_0$. In order to prove the first estimate, we join the slices $y=0$ and $y=y_0$. For the second one, we join $Z_{y_0}(u)$ and $z+v$. More precisely, we consider the mappings
\[
 \Phi_1(h,u)=\iota_{hy_0}(u),\qquad
 \Phi_2(h,u)=(1-h)Z_{y_0}(u)+h(z+v)\qquad (0\le h\le1)
\]
on $[0,1]\times U_0$.
We first give a common estimate on $[0,1]\times\partial U_0$. Let $a=Z_{y_0}(u)-z-v$. By \eqref{eq:slicebound} and $z=Z_{y_0}(u_0)$,
\[
 |a|=\big|(Z_{y_0}(u)-u)-(Z_{y_0}(u_0)-u_0)\big|\le\eps |v|.
\]
For the two mappings, the arguments of $K_{\lambda,z}$ are
\[
 \begin{aligned}
 Z_{hy_0}(u)&=z+v+b^{(1)},\qquad &b^{(1)}&=a+Z_{hy_0}(u)-Z_{y_0}(u),\\
 \Phi_2(h,u)&=z+v+b^{(2)}, &b^{(2)}&=(1-h)a,
 \end{aligned}
\]
respectively.
Therefore, for $b\in\{b^{(1)},b^{(2)}\}$, we get
\[
 |b|\le\eps |v|+L_Z\rho_\perp\le |v|/8+3\rho/32.
\]
For $u\in\partial U_0$, we have $|v|\ge\rho-|u_0|\ge3\rho/4$. It follows that $|b|\le|v|/4$. Since $v$ is real, then
\[
 \operatorname{Re}\sum_k(v_k+b_k)^2
 \ge |v|^2-2|v||b|-|b|^2\ge\tfrac7{16}|v|^2 .
\]
Therefore, the absolute value of the kernel on the side is bounded by $e^{-c_0\lambda}$ with $c_0=\tfrac7{16}(3\rho/4)^2$. Because $\Phi_1$ and $\Phi_2$ have uniformly bounded Lipschitz constants, we get each of the two lateral integrals, multiplied by $c_\lambda$, is bounded in absolute value by
\[
 C\lambda^{n_0/2}e^{-c_0\lambda}\le C'e^{-c\lambda}
 \qquad(0<c<c_0).
\]

We now take $g(h,u)=X_0+u+hy_0$. Since $\Phi_1=(\xi,Z)\circ g$, by Lemma~\ref{lem:identity} and the formula following \eqref{eq:wedge}, the equality $\Phi_1^*d(K_{\lambda,z}\omega_j)=0$ holds almost everywhere. After applying Lemma~\ref{lem:stokes} with the orientation $dh\wedge du$, we obtain the following
\[
 c_\lambda\int_{U_0}\iota_{y_0}^*(K_{\lambda,z}\omega_j)-(V_\lambda)_j(z)
 =-c_\lambda\int_{[0,1]\times\partial U_0}\Phi_1^*(K_{\lambda,z}\omega_j).
\]
Here the lateral face carries the boundary orientation induced by $dh\wedge du$ and the first estimate follows from the bound on the lateral integral.

For $\Phi_2$, we then apply Lemma~\ref{lem:stokes} to the closed form $K_{\lambda,z}\omega_0$ on $P^*$. 
At $h=0$, the integral multiplied by $c_\lambda$ is $M_\lambda(x)$. 
At $h=1$, the mapping $u\mapsto z+u-u_0$ pulls $\omega_0$ back to $du_1\wedge\cdots\wedge du_{n_0}$. 
This implies that
\[
 M_\lambda(x)=c_\lambda\int_{U_0}e^{-\lambda|v|^2}\,du+O(e^{-c\lambda})
 =1+O(e^{-c'\lambda}).
\]
Here we have used $c_\lambda\int_S e^{-\lambda|v|^2}\,du=1$ and
\[
 c_\lambda\int_{S\setminus U_0} e^{-\lambda|v|^2}\,du
 \le e^{-9\lambda\rho^2/32}c_\lambda\int_S e^{-\lambda|v|^2/2}\,du
 =2^{n_0/2}e^{-9\lambda\rho^2/32},
\]
since $|v|\ge3\rho/4$ for $u\in S\setminus U_0$.
\end{proof}

\begin{proposition}\label{prop:entire}
For $x\in\mathcal U_{\rm in}$, $y\in\operatorname{supp}\mu_x$ and any admissible direction $W_y^0=e_0+w_y^0$ at $q_y$, we have
\begin{equation}\label{eq:sampleapp}
 |V_\lambda(Z(x))-w_y^0|\le C_*\bigl(d(x)+\lambda^{-1/2}\bigr)
\end{equation}
uniformly for $\lambda\ge1$.
\end{proposition}
\begin{proof}
As above, let $x=X_0+u_0+y_0$, $x_u=X_0+u+y_0$ and $v=u-u_0$. 
For $y\in\operatorname{supp}\mu_x$, we have $|x-y|\le d(x)$. 
Thus $|x_u-y|\le |v|+d(x)$ and $d(x_u)\le |v|+d(x)$. 
By using Lemma~\ref{lem:directions}, we obtain that for any $u\in U_0$
\[
 |w_{x_u}-w_y^0|\le C\bigl(d(x_u)+|x_u-y|\bigr)\le 2C\bigl(d(x)+|v|\bigr).
\]
For $0\le j\le n_0$, we denote $\iota_{y_0}^*\omega_j=A_j(u)\,du$. 
By applying \eqref{eq:wedge} to $u\mapsto x_u$, we have $A_j(u)=(w_{x_u})_jA_0(u)$ almost everywhere. 
So we can implie that
\[
 |A_j(u)-(w_y^0)_j A_0(u)|\le C |A_0(u)|\bigl(d(x)+|v|\bigr)
 \qquad(1\le j\le n_0).
\]
As $w_y^0$ is fixed and the coefficients $A_j$ are measurable, we get that both sides of the inequality are measurable.
Thus no measurable choice of $w_{x_u}$ is needed.

On each fixed slice, Hadamard's inequality gives
$|A_0(u)|=|\det_\C D_u Z_{y_0}(u)|\le L_Z^{n_0}$ almost everywhere,
with a bound independent of $y_0$.
On the slice through $x$, \eqref{eq:slicebound} gives $Z_{y_0}(u)-Z(x)=v+b$ with $|b|\le\eps|v|$.
As in the proof of Lemma~\ref{lem:gaussshift}, we have $|K_{\lambda,Z(x)}(Z_{y_0}(u))|\le e^{-c_1\lambda|v|^2}$ on $U_0$. Combining the preceding estimate with Lemma~\ref{lem:gaussshift} and making the change of variables $v'=\sqrt{\lambda}\,v$, we obtain
\[
 \begin{aligned}
 |V_\lambda(Z(x))-M_\lambda(x)w_y^0|
 &\le Ce^{-c\lambda}
    +C c_\lambda\int_{U_0}e^{-c_1\lambda|v|^2}\bigl(d(x)+|v|\bigr)\,du\\
 &\le C'\bigl(d(x)+\lambda^{-1/2}\bigr).
 \end{aligned}
\]
Since $q_y,q_y+r_0W_y^0\in\overline\Omega$, we have $|W_y^0|\le\operatorname{diam}(\Omega)/r_0$ in the original norm. In particular $w_y^0$ is uniformly bounded. Now \eqref{eq:sampleapp} follows from $M_\lambda(x)=1+O(e^{-c\lambda})$ and the equivalence of the two norms.
\end{proof}

\subsection{A holomorphic family of discs in the domain}

We return to the original norm. Enlarging $C_*$ in \eqref{eq:sampleapp} if necessary, we may use that estimate in this norm. Put $M_W=\operatorname{diam}(\Omega)/r_0$. Take $U_1=\mathcal U_{\rm in}$ in Proposition~\ref{prop:attached}. For a sufficiently small $t>0$, let $(Q,B)$ be the disc given by this proposition. Fix $t$ and choose $r>0$ such that
\begin{equation}\label{eq:radius}
 r\le r_0,\qquad r M_W\le R_*/4,\qquad C_*r\le R_*t/4.
\end{equation}
For any $e^{i\theta}\in\partial\D$, we have $B(e^{i\theta})=Z(x(\theta))$ by \eqref{eq:mixedtrace}. Since $|W_y^0|\le M_W$ for $y\in\operatorname{supp}\mu_{x(\theta)}$, it follows from \eqref{eq:sampleapp} that
\[
 |V_\lambda(B(e^{i\theta}))|
 \le M_W+|e_0|+C_*\bigl(d(x(\theta))+\lambda^{-1/2}\bigr).
\]
As $d$ is bounded on $\mathcal U_{\rm in}$, the maximum principle implies that the family $\{V_\lambda\circ B:\lambda\ge1\}$ is uniformly bounded on $\D$. By Montel's theorem there exists a sequence $\lambda_j\to\infty$ such that $V_{\lambda_j}\circ B$ converges uniformly on compact subsets of $\D$ to some $V\in\mathcal O(\D,P)$. Let
\begin{equation}\label{eq:final}
 F_\lambda(\zeta,s)=Q(\zeta)+s(e_0+V_\lambda(B(\zeta))),\qquad
 F(\zeta,s)=Q(\zeta)+s(e_0+V(\zeta)).
\end{equation}

Then $F_{\lambda_j}\to F$ uniformly on compact subsets of $\D\times\D_r$. It remains to show that $F(\D\times\D_r)\subset\Omega$. Denote by $\Pois[\psi]$ the Poisson integral of $\psi$ on $\D$.

\begin{proposition}\label{prop:inside}
For each $\zeta\in\D$ and all $|s|<r$ we have
\begin{equation}\label{eq:margin}
 \overline B\bigl(F(\zeta,s),\tfrac12 R_*t\Pois[\psi](\zeta)\bigr)
 \subset\overline{\Omega}.
\end{equation}
Consequently $F$ maps $\D\times\D_r$ into $\Omega$.
\end{proposition}
\begin{proof}
Let $|s|<r$ and let $\Lambda$ be a real linear functional of norm one. Put $H=h_{\overline\Omega}(\Lambda)$. We first estimate $\Lambda(F_\lambda(e^{i\theta},s))$. For convenience, write $x=x(\theta)$, $\tau=\tau(x,\theta)$ and $v_\lambda=V_\lambda(Z(x))$. Recall that $0\le\tau<1$ by \eqref{eq:displaced}.

For any $y\in\operatorname{supp}\mu_x$, by \eqref{eq:plaque} and \eqref{eq:radius}, we have $z_y=q_y+sW_y^0\in\overline\Omega$ and
\[
 |z_y-q_0|\le |q_y-q_0|+r M_W\le R_*/2 .
\]
Since $\CB(a_*,R_*)\subset\Omega$, we have $\CB(a_*+z_y-q_0,R_*/2)\subset\Omega$. Therefore, $\Lambda(a_*+z_y-q_0)\le H-R_*/2$. By using $h_{\rm in}=a_*-q_0$, we then obtain
\[
 \Lambda(z_y+\tau h_{\rm in})
 =(1-\tau)\Lambda(z_y)+\tau\Lambda(a_*+z_y-q_0)
 \le H-\tfrac12R_*\tau .
\]

On the other hand, by \eqref{eq:sampleapp},
\[
 |\Lambda(s(v_\lambda-w_y^0))|\le |s|\,|v_\lambda-w_y^0|
 \le C_*r\bigl(d(x)+\lambda^{-1/2}\bigr).
\]
After adding the two estimates, we obtain
\[
 \Lambda(q_y+\tau h_{\rm in}+s(e_0+v_\lambda))
 \le H-\tfrac12R_*\tau+C_*r\bigl(d(x)+\lambda^{-1/2}\bigr).
\]
Only $q_y$ depends on $y$ in this inequality. Integrating with respect to $\mu_x$ and using $\int q_y\,d\mu_x(y)=\bar q(x)$ and \eqref{eq:mixedtrace}, we have
\[
 \begin{aligned}
 \Lambda(F_\lambda(e^{i\theta},s))
 &\le H-\tfrac12 R_*\tau+C_*r(d(x)+\lambda^{-1/2})\\
 &\le H-\tfrac12 R_*t\psi(e^{i\theta})+C_*r\lambda^{-1/2},
 \end{aligned}
\]
where the last inequality follows from $\tau=t(d(x)+\psi(e^{i\theta}))$ and $C_*r-R_*t/2\le -R_*t/4$ by \eqref{eq:radius}.

For fixed $s$, $\Lambda(F_\lambda(\cdot,s))$ is harmonic in $\D$ and continuous on $\overline\D$. Applying the Poisson formula first and then letting $\lambda=\lambda_j\to\infty$, we obtain for each $\zeta\in\D$
\[
 \Lambda(F(\zeta,s))\le H-\tfrac12 R_*t\Pois[\psi](\zeta).
\]
Thus for $|w|\le\tfrac12R_*t\Pois[\psi](\zeta)$, we have $\Lambda(F(\zeta,s)+w)\le H$. As $\Lambda$ is arbitrary and $\overline\Omega$ is closed and convex, we get \eqref{eq:margin}. Moreover, $\psi$ is nonnegative and is positive on an arc. Thus we obtain $\Pois[\psi](\zeta)>0$ for every $\zeta\in\D$, and this implies that $F(\zeta,s)\in\operatorname{int}\overline\Omega=\Omega$.
\end{proof}

\begin{proof}[Proof of Theorem~\ref{thm:geom}]
We first consider the holomorphic mapping $F$ defined by \eqref{eq:final}. By Proposition~\ref{prop:inside}, $F(\D\times\D_r)\subset\Omega$. Since $Q$ and $V$ take values in $P$, the projection of $F(\zeta,s)$ onto $K_0$ along $P$ is $se_0$. Thus $F$ depends nontrivially on $s$. Finally, $F(\cdot,0)=Q$ has the required boundary values on $J$ by Proposition~\ref{prop:attached}, which completes the proof.
\end{proof}

\begin{proof}[Proof of Theorem~\ref{thm:main}]
Suppose that $p\in\partial D$ is a locally convex boundary point and take a ball $U$ centered at $p$ with $D\cap U$ convex. By Lemma~\ref{lem:peak} we can apply Theorem~\ref{thm:geom} with $M=\partial D\cap U$. Let $F$ be the mapping given by that theorem. Since $F(\cdot,0)$ takes its boundary values in $M$ on a set of positive measure, Proposition~\ref{prop:rigidity} implies $F(\zeta,s)=F(\zeta,0)$ for any $(\zeta,s)\in\D\times\D_r$, a contradiction.
\end{proof}

\vspace*{3mm}
\noindent\textbf{AI Disclosure.}
During the preparation and revision of this manuscript, the authors used OpenAI's ChatGPT for language editing and to improve the clarity of the mathematical exposition. The authors have manually reviewed and edited all AI-generated content and take full responsibility for the accuracy, completeness, and originality of the entire manuscript.


\begin{thebibliography}{99}
\bibitem{Antonakoudis} S. M. Antonakoudis, \emph{Isometric disks are holomorphic}, Invent. Math. \textbf{207} (2017), 1289--1299. 

\bibitem{BMT} Z. M. Balogh, R. Monti and J. T. Tyson, \emph{Frequency of Sobolev and quasiconformal dimension distortion}, J. Math. Pures Appl. (9) \textbf{99} (2013), no. 2, 125--149. 

\bibitem{BTrev} M. S. Baouendi and F. Tr\`eves, \emph{A property of the functions and distributions annihilated by a locally integrable system of complex vector fields}, Ann. of Math. (2) \textbf{113} (1981), 387--421. 

\bibitem{Bers} L. Bers, \emph{Spaces of Riemann surfaces as bounded domains}, Bull. Amer. Math. Soc. \textbf{66} (1960), 98--103.

\bibitem{Bishop} E. Bishop, \emph{Differentiable manifolds in complex Euclidean space}, Duke Math. J. \textbf{32} (1965), 1--21. 

\bibitem{GL} F. P. Gardiner and N. Lakic, \emph{Quasiconformal Teichm\"uller Theory}, Mathematical Surveys and Monographs, vol. 76, American Mathematical Society, Providence, RI, 2000. 

\bibitem{GM} D. Gekhtman and V. Markovic, \emph{Classifying complex geodesics for the Carath\'eodory metric on low-dimensional Teichm\"uller spaces}, J. Anal. Math. \textbf{140} (2020), 669--694. 

\bibitem{GS} S. Gupta and H. Seshadri, \emph{On domains biholomorphic to Teichm\"uller spaces}, Int. Math. Res. Not. IMRN 2020, no. 8, 2542--2560. 

\bibitem{Katznelson} Y. Katznelson, \emph{An Introduction to Harmonic Analysis}, 3rd ed., Cambridge Mathematical Library, Cambridge University Press, 2004.

\bibitem{Kim} K.-T. Kim, \emph{On the automorphism groups of convex domains in $\C^n$}, Adv. Geom. \textbf{4} (2004), 33--40. 

\bibitem{KLW} L. Kuai, K. Liu and Y. Wu, \emph{Rigidity of complex bounded domains with finite-volume quotients}, preprint, {arXiv:1801.00459v3} (2026).

\bibitem{Lempert} L. Lempert, \emph{La m\'etrique de Kobayashi et la repr\'esentation des domaines sur la boule}, Bull. Soc. Math. France \textbf{109} (1981), 427--474. 

\bibitem{LPW} J. Liu, X. Pu and L. Wang, \emph{Local convexity obstructions for bounded realizations of Teichm\"uller space}, preprint, {arXiv:2611.04653v1} (2026).

\bibitem{LW} J. Liu and H. Wang, \emph{Localization of the Kobayashi metric and applications}, Math. Z. \textbf{297} (2021), 867--883.

\bibitem{Markovic} V. Markovi\'c, \emph{Carath\'eodory's metrics on Teichm\"uller spaces and L-shaped pillowcases}, Duke Math. J. \textbf{167} (2018), 497--535. 

\bibitem{NP} N. Nikolov and P. Pflug, \emph{Behavior of the Bergman kernel and metric near convex boundary points}, Proc. Amer. Math. Soc. \textbf{131} (2003), 2097--2102. 

\bibitem{Pic} S. K. Pichorides, \emph{On the best values of the constants in the theorem of M. Riesz, Zygmund and Kolmogorov}, Studia Math. \textbf{44} (1972), 165--179. 

\bibitem{PW} X. Pu and L. Wang, \emph{Geometry of bounded domains with piecewise smooth boundary}, preprint, {arXiv:2604.27337v3} (2026).

\bibitem{Sibony} N. Sibony, \emph{Une classe de domaines pseudoconvexes}, Duke Math. J. \textbf{55} (1987), 299--319.

\bibitem{Tanigawa} H. Tanigawa, \emph{Holomorphic mappings into Teichm\"uller spaces}, Proc. Amer. Math. Soc. \textbf{117} (1993), 71--78.

\bibitem{Whitney} H. Whitney, \emph{Geometric Integration Theory}, Princeton Mathematical Series, vol. 21, Princeton University Press, 1957.
\end{thebibliography}
\end{document}